\documentclass[11pt,reqno]{amsart}

\usepackage[T1]{fontenc}
\usepackage{lmodern}
\usepackage{amsmath,amssymb,amsthm,mathrsfs}
\usepackage[letterpaper,top=1.05in,bottom=1.05in,textwidth=5.6in,centering]{geometry}
\usepackage[hidelinks]{hyperref}
\usepackage[expansion=false]{microtype}
\hypersetup{
  pdftitle={Thompson's group factor and the von Neumann-Day problem},
  pdfauthor={Baojie Jiang and Wenming Wu},
  pdfkeywords={Thompson group, free group factor, von Neumann-Day problem,
    generalized Bernoulli action, cost}
}

\newtheorem{main}{Theorem}

\newtheorem{theorem}{Theorem}[section]
\newtheorem{proposition}[theorem]{Proposition}
\newtheorem{lemma}[theorem]{Lemma}
\newtheorem{corollary}[theorem]{Corollary}

\newcommand{\id}{\operatorname{id}}
\newcommand{\N}{\mathbb N}
\newcommand{\Z}{\mathbb Z}
\newcommand{\C}{\mathbb C}
\newcommand{\vtensor}{\mathbin{\overline\otimes}}
\newcommand{\tr}{\operatorname{tr}}
\newcommand{\supp}{\operatorname{supp}}
\newcommand{\Cr}{C^*_{\mathrm r}}
\newcommand{\arxiv}[1]{\href{https://arxiv.org/abs/#1}{arXiv:#1}}

\title[Thompson's group factor and the von Neumann--Day problem]
  {Thompson's group factor and the \mbox{von Neumann--Day problem}}
\author{Baojie Jiang}
\address[Baojie Jiang]{School of Mathematical Sciences, Chongqing Normal University,
University Town, Shapingba District, Chongqing 401331, China}
\email{jiangbaojie@gmail.com}

\author{Wenming Wu}
\address[Wenming Wu]{School of Mathematical Sciences, Chongqing Normal University,
University Town, Shapingba District, Chongqing 401331, China}
\email{wuwm@amss.ac.cn}
\date{December 13, 2026}
\subjclass[2020]{46L36, 46L55, 20F65, 37A20, 46L05}
\keywords{Thompson group, free group factor, von Neumann--Day problem,
  generalized Bernoulli action, cost}

\begin{document}

\begin{abstract}
  We give a negative answer to Popa's von Neumann--Day problem for
  finite factors. The nonamenable $\mathrm{II}_1$ factor $\mathcal L(F)$
  of Thompson's group $F$ contains no copy of the free group factor
  $\mathcal L(\mathbb F_2)$. We prove this by showing that
  for each $d\ge1$ the only $*$-homomorphism from $\Cr(\mathbb F_2)$
  to $M_d(\mathcal L(F))$ is the zero map.

  We also construct an ergodic nonamenable probability measure
  preserving equivalence relation all of whose subrelations have cost
  at most one, answering a question of Gaboriau in the negative.
  No restriction of this relation to a set of positive measure contains
  the orbit relation of an essentially free probability measure
  preserving action of $\mathbb F_2$.
\end{abstract}

\maketitle

\section{Introduction}\label{s:intro}

Does every nonamenable $\mathrm{II}_1$ factor contain a copy of the
free group factor $\mathcal L(\mathbb F_2)$ or, equivalently, two
free Haar unitaries? Here $\mathbb F_2$ is the free group on two
generators.
Popa posed the question for nonhyperfinite $\mathrm{II}_1$ factors in
\cite[p.~70]{Po86} and \cite[Problem~3.1.1]{Po95}.
The question is known as the von Neumann--Day problem for finite
factors \cite[p.~391]{BV}.

For a countable discrete group $G$, let $\Cr(G)$ and $\mathcal L(G)$
denote the reduced group $C^*$-algebra and the group von Neumann
algebra of $G$, respectively.
If $G$ contains a nonabelian free subgroup,
then $\mathcal L(\mathbb F_2)$ embeds into $\mathcal L(G)$.
The converse fails.
Let $\Lambda$ be a countable nonamenable group with no nonabelian
free subgroup. Such groups exist by a theorem of Ol'shanskii \cite{Ol}.
Consider the restricted wreath product $G=\Z\wr\Lambda$.
Since a nonabelian free group has no nontrivial abelian normal
subgroup, the quotient map $G\to\Lambda$ with abelian kernel would
embed any nonabelian free subgroup of $G$ into $\Lambda$. Hence
$G$ has no such subgroup. By Gaboriau and Lyons \cite[Corollary~3]{GL},
$\mathcal L(G)$ contains a copy of $\mathcal L(\mathbb F_2)$.

Berendschot and Vaes \cite[Theorem~B]{BV} proved that
$\mathcal L(\mathbb F_2)$ admits a measure equivalence embedding into
every nonamenable $\mathrm{II}_1$ factor. Roydor
\cite[Proposition~3.4]{Roy} extended the embedding theorem to all noninjective
von Neumann algebras. A measure equivalence embedding allows an
auxiliary finite von Neumann algebra. Popa's question asks for a copy
of $\mathcal L(\mathbb F_2)$ in the given factor.

Brin and Squier \cite[Theorem~3.1]{BS} proved that Thompson's group
$F$ contains no nonabelian free subgroup. Heo \cite[p.~186]{Heo}
suggested the group factor of $F$ as a possible counterexample to the
von Neumann--Day problem.
By Jolissaint \cite[Theorem~A]{Jo}, $\mathcal L(F)$ is a McDuff
$\mathrm{II}_1$ factor. The nonamenability of $F$, proved by OpenAI
\cite{O}, implies that $\mathcal L(F)$ is nonamenable.

A related question concerns orbit equivalence relations.
Let $G$ be a countable nonamenable group. Gaboriau and Lyons
\cite[Theorem~1]{GL} proved that the orbit relation of the Bernoulli
shift of $G$ with base $[0,1]$ equipped with Lebesgue measure contains
the orbit relation of an essentially free ergodic probability measure
preserving action of $\mathbb F_2$. Bowen \cite[Theorem~1.1]{Bow}
extended the result to every nontrivial standard probability space
as base.

Bowen, Hoff and Ioana \cite[Remark~1.2]{BHI} formulate the question
for an arbitrary ergodic nonamenable countable probability measure
preserving equivalence relation $\mathsf S$ on a standard probability
space $(X,\nu)$. Must $\mathsf S$ contain the orbit relation of an
essentially free ergodic probability measure preserving action of
$\mathbb F_2$ on $(X,\nu)$?
Their Theorem~A gives an affirmative answer after passing to the
Bernoulli extension of $\mathsf S$ with any nonatomic base.

In \cite[Problem~28.14]{KM} and \cite[Problem~8.51]{CBER} the
$\mathbb F_2$-action need not be ergodic. Bowen \cite[Question~1]{Bow}
requires ergodicity and assumes that $\mathsf S$ arises from an
essentially free ergodic probability measure preserving action of a
countable nonamenable group. In this setting Gaboriau and Lyons
\cite{GL} ask for a free ergodic action of some noncyclic free group.
For general $\mathsf S$ they ask for an ergodic nonamenable treeable
subrelation.

Gaboriau \cite[Question~5.16]{HDR} asked whether every nonhyperfinite
measured equivalence relation contains a treeable subrelation of cost
greater than one. See also \cite[Question~10.3]{ICM} for the ergodic
probability measure preserving case.

\subsection{Main results}

\begin{samepage}
\begin{main}\label{t:A}
Let $F$ be Thompson's group. For every $d\ge1$, any $*$-homomorphism
$\Cr(\mathbb F_2)\to M_d(\mathcal L(F))$ is zero. In particular, for
every nonzero projection $p\in M_d(\mathcal L(F))$
there is no unital normal embedding
\[
 \mathcal L(\mathbb F_2)\longrightarrow pM_d(\mathcal L(F))p.
\]
\end{main}
\end{samepage}

Thus $\mathcal L(F)$ is a counterexample to the von Neumann--Day
problem for finite factors, answering the first question in
\cite[Problem~3.1.1]{Po95}. The proof of Theorem~\ref{t:A} itself
does not use the nonamenability of $F$. Since $\mathcal L(F)$ is
McDuff, this example does not address Popa's questions for factors
without property $\Gamma$ or with property~\textup{(T)}.

Every amplification $\mathcal L(F)^t$, $t>0$, is isomorphic to a
corner as in Theorem~\ref{t:A}. Thus $\mathcal L(\mathbb F_2)$ is
not a least element among nonamenable $\mathrm{II}_1$ factors under
either embeddability or stable embeddability in the sense of Popa
and Vaes \cite[\S1]{PV}.

We obtain the obstruction in Theorem~\ref{t:A} by comparing the
matrix norm growth in Theorem~\ref{t:B} with that for the left
regular representation of the free group.
Fix a free basis of the free group $\mathbb F_r$ of rank $2\le r<\infty$.
Let $B_N$ be the ball of radius $N$ about the identity in the word metric.
Write $\mathrm U(\mathcal A)$ for the unitary group of a unital
$C^*$-algebra $\mathcal A$. For a group homomorphism
$\varphi:\mathbb F_r\to\mathrm U(\mathcal A)$, set
\[
 \mathbf t_N(\varphi)=[\varphi(h)^*\varphi(k)]_{k,h\in B_N}.
\]

\begin{samepage}
\begin{main}\label{t:B}
Let $2\le r<\infty$ and $q=2r-1$. For every $d\ge1$, every nonzero
projection $p\in M_d(\mathcal L(F))$ and every group homomorphism
$\varphi:\mathbb F_r\to\mathrm U(pM_d(\mathcal L(F))p)$, we have
\[
 \lim_{N\to\infty}\|\mathbf t_N(\varphi)\|^{1/N}=q.
\]
\end{main}
\end{samepage}

For the left regular representation $\lambda_{\mathbb F_r}$ of the
free group $\mathbb F_r$, Proposition~\ref{p:regular} gives
\[
 \lim_{N\to\infty}\|\mathbf t_N(\lambda_{\mathbb F_r})\|^{1/N}=\sqrt q.
\]
For $r=2$, a nonzero $*$-homomorphism as in Theorem~\ref{t:A}
would increase the growth rate from $\sqrt3$ to $3$, contradicting
complete contractivity. If $\varphi$ varies with $N$, the infimum
of $\|\mathbf t_N(\varphi)\|^{1/N}$ over representations in $\Cr(F)$
tends to $\sqrt q$ (Corollary~\ref{c:nonuniform}).

For a Hilbert space $\mathscr K$, write $\mathcal B(\mathscr K)$ for
the algebra of bounded operators on $\mathscr K$. The map
$x\mapsto x\otimes1$ embeds $\mathcal L(\mathbb F_2)$ into
$\mathcal B(\ell^2(\mathbb F_2))\vtensor\mathcal L(F)$.
Corollary~\ref{c:expectation}(1) shows that no corner of
$\mathcal B(\mathscr K)\vtensor\mathcal L(F)$ admits a conditional
expectation onto a copy of $\mathcal L(\mathbb F_2)$, even if the
expectation is allowed to be nonnormal. The key observation is that
Theorem~\ref{t:B} extends to these corners whenever conjugation by
$\varphi(\mathbb F_r)$ preserves a state on the corner
(Proposition~\ref{p:invariant}).

Consider a measure equivalence embedding of $\mathcal L(\mathbb F_2)$
into $\mathcal L(F)$ with auxiliary finite von Neumann algebra
$\mathcal Q_0$. In this paragraph we assume separable Hilbert
spaces and separable preduals as in \cite[\S5]{BV}.
By Berendschot and Vaes \cite[Lemma~5.3]{BV}, for all sufficiently
large $n$ the direct sum of $n$ copies of the bimodule is realized
by a normal unital embedding
\[
 \theta:\mathcal L(\mathbb F_2)\longrightarrow
 p\bigl(\mathcal Q\vtensor\mathcal L(F)\bigr)p.
\]
Here $\mathcal Q=M_n(\C)\vtensor\mathcal Q_0^{\mathrm{op}}$,
where $\mathcal Q_0^{\mathrm{op}}$ is the opposite algebra of
$\mathcal Q_0$, and $p$ is a nonzero projection. Choose a faithful
normal tracial state $\tau_0$ on $\mathcal Q_0$ and equip the corner
with the normalized restriction of
$\tr_n\otimes\tau_0^{\mathrm{op}}\otimes\tau_F$. There is then a
normal trace-preserving conditional expectation onto the range of
$\theta$. The bimodule
$pL^2(\mathcal Q\vtensor\mathcal L(F))$ is \emph{coarse}, meaning
that $(a\otimes y^{\mathrm{op}})\xi=\theta(a)\xi(y\otimes1)$
extends to a normal representation of
$\mathcal L(\mathbb F_2)\vtensor\mathcal Q^{\mathrm{op}}$
\cite[\S3.2]{Roy}. Even without coarseness,
Corollary~\ref{c:expectation}(2) implies that both $\mathcal Q$
and $\mathcal Q_0$ are nonamenable and neither embeds normally
into $\mathcal L(F)$.

Let $D$ be the set of dyadic rationals in $(0,1)$ and $(Y_0,\mu_0)$ a
nontrivial standard probability space. Thompson's group $F$ acts on $D$
by evaluation. The generalized Bernoulli action of $F$ on
$(Y,\mu)=(Y_0^D,\mu_0^D)$ permutes the coordinates by
$(gy)_t=y_{g^{-1}(t)}$. Write $\mathsf R$ for the orbit relation and
$\mu_B=\mu(B)^{-1}\mu|_B$ for the normalized measure on a measurable
set $B\subseteq Y$ of positive measure.

\begin{samepage}
\begin{main}\label{t:C}
The action $F\curvearrowright(Y,\mu)$ is essentially free, ergodic and
probability measure preserving. The orbit relation $\mathsf R$
is nonamenable. For every measurable subset $B\subseteq Y$ of positive
measure the following hold.
\begin{enumerate}
\item The restriction $\mathsf R|_B$ contains no orbit equivalence
relation of an essentially free probability measure preserving action
of $\mathbb F_2$ on $(B,\mu_B)$.
\item Every countable measured subrelation $\mathsf S\subseteq\mathsf R|_B$
has cost $C_{\mu_B}(\mathsf S)\le1$.
If $\mathsf S$ is treeable, then $\mathsf S$ is hyperfinite almost everywhere.
\end{enumerate}
\end{main}
\end{samepage}

Theorem~\ref{t:C}(1) shows that the Bernoulli extension in the
theorem of Bowen, Hoff and Ioana cannot be omitted, even if one
drops the ergodicity requirement on the $\mathbb F_2$-action.
Theorem~\ref{t:C}(2) answers the treeability questions of Gaboriau
and Lyons \cite{GL} and of Gaboriau \cite{HDR,ICM} in the negative.
It also shows that the cost bound in \cite[Theorem~12.2(i)]{K}
does not imply hyperfiniteness, answering \cite[Remark~12.4]{K}.
Corollary~\ref{c:borel} gives a counterexample to the Borel dichotomy
in \cite[Problem~28.7]{KM}. Corollary~\ref{c:spectrum} shows that
every restriction of $\mathsf R$ to a set of positive measure has
cost spectrum $\{1\}$, answering a question of Kechris
\cite[p.~719]{K21}.

\subsection{Ideas of the proof}
The transposed Gram matrix in Theorem~\ref{t:B} arises from a trace
estimate for commuting subgroups of $F$.
On $L^2(M_d(\mathcal L(F)))p$, the group $F$ acts by left
multiplication and $h\in\mathbb F_r$ acts by right multiplication
by $\varphi(h)^*$. In Lemma~\ref{l:cross} we interchange the
coefficients of two commuting subgroups of $F$ in a trace pairing.
Cyclicity of the trace then puts $\varphi(h)^*\varphi(k)$ in row $k$
and column $h$. Section~\ref{ss:regular} estimates the resulting
matrix for the left regular representation by counting cancellations
and overlapping occurrences of reduced words.

In Section~\ref{ss:projections} we associate to each subgroup $K\le F$
the projection $p_K$ onto the vectors satisfying a reduced norm
estimate for $K\times\mathbb F_r$. If
$\liminf_N\|\mathbf t_N(\varphi)\|^{1/N}<q$, we can choose the
parameter in the estimate so that $p_F=0$ while
$1-p_H$ and $1-p_K$ are orthogonal whenever $H$ and $K$ commute
elementwise (Section~\ref{ss:trace}).

The main difficulty is to show that these orthogonality relations
force $p_F=1$. In Section~\ref{s:points} we prove that passing from
$K$ to the pointwise stabilizer of a finite set leaves $p_K$ unchanged.
It follows that the projections for subgroups of prescribed support
commute. On their joint spectrum we select points of $[0,1]$
equivariantly. We use these points to subdivide $[0,1]$ and retain
the dyadic intervals whose interiors contain infinitely many distinct
selected points. On each resulting spectral subspace the estimate
holds for the subgroup fixing the retained intervals pointwise.
Eventual equivariance of the interval parametrizations allows us to
pass from these stabilizers to $F$ (Section~\ref{ss:subdivisions}).

For Theorem~\ref{t:C}, Fujiwara's construction of a permutational
wreath product inside $F$ \cite{Fuji} allows us to embed the crossed product
$L^\infty(Y,\mu)\rtimes F$ into $\mathcal L(F)$. An essentially free
measure preserving $\mathbb F_2$-action with orbits in $\mathsf R|_B$
would then give a copy of $\mathcal L(\mathbb F_2)$ in a corner
of $\mathcal L(F)$, contradicting Theorem~\ref{t:A}. In
Section~\ref{s:applications} we deduce the cost bound by showing that
a subrelation of cost greater than one would give such an action on
a set of positive measure.

\section{Preliminaries}\label{s:prelim}

\subsection{Group algebras and traces}\label{ss:groups}
Let $G$ be a countable discrete group with identity $e$. We write
$\mathbf 1_A$ for the indicator function of a set $A$ and
$\delta_g=\mathbf 1_{\{g\}}$ for $g\in G$.

The group algebra $\C[G]$ consists of the finitely supported functions
$G\to\C$, with convolution and involution given by
\[
 (f*h)(t)=\sum_{s\in G}f(s)h(s^{-1}t),\qquad
 f^*(t)=\overline{f(t^{-1})}.
\]
For $g,h\in G$, we have $\delta_g*\delta_h=\delta_{gh}$ and
$\delta_g^*=\delta_{g^{-1}}$.

For a Hilbert space $\mathscr H$, write $\mathcal B(\mathscr H)$ for
the algebra of bounded operators on $\mathscr H$ and $\mathrm U(\mathscr H)$
for the unitary group of $\mathscr H$. Inner products are linear in the first variable.
A \emph{unitary representation} of $G$ on $\mathscr H$ is a group
homomorphism $\pi:G\to\mathrm U(\mathscr H)$. The linear extension
$\pi(f)=\sum_{g\in G}f(g)\pi(g)$ defines a $*$-representation
of $\C[G]$ on $\mathscr H$.

The \emph{left regular representation} $\lambda_G$ of $G$ on $\ell^2(G)$
is given by $\lambda_G(g)\delta_h=\delta_{gh}$. For $f\in\C[G]$ and
$\xi\in\ell^2(G)$, we have $\lambda_G(f)\xi=f*\xi$.
Since $\lambda_G(f)\delta_e=f$, the representation of $\C[G]$ is faithful.

The reduced group $C^*$-algebra $\Cr(G)$ and the group von Neumann
algebra $\mathcal L(G)$ are the norm closure and the strong operator
closure of $\lambda_G(\C[G])$ in $\mathcal B(\ell^2(G))$, respectively.
Thus $\mathcal L(G)=\lambda_G(G)''$. We identify $\C[G]$ with
$\lambda_G(\C[G])$ and write $\|x\|=\|\lambda_G(x)\|$ for $x\in\C[G]$.

For $H\le G$, we identify $\C[H]$ with a subalgebra of $\C[G]$ by
extension by zero and use the canonical inclusions
$\Cr(H)\subseteq\Cr(G)$ and $\mathcal L(H)\subseteq\mathcal L(G)$
\cite[Proposition~1.3.11]{AP}.

For a countable discrete group $K$, the identification
$\ell^2(G\times K)=\ell^2(G)\otimes\ell^2(K)$ gives
$\lambda_{G\times K}(g,k)=\lambda_G(g)\otimes\lambda_K(k)$.
Consequently,
\[
 \Cr(G\times K)=\Cr(G)\otimes_{\min}\Cr(K),\qquad
 \mathcal L(G\times K)=\mathcal L(G)\vtensor\mathcal L(K).
\]

Here $\otimes_{\min}$ denotes the minimal $C^*$-tensor product and
$\vtensor$ the spatial tensor product of von Neumann algebras.

A tracial von Neumann algebra $(\mathcal A,\tau)$ is a von Neumann
algebra $\mathcal A$ equipped with a faithful normal tracial state $\tau$.
We denote by $L^2(\mathcal A,\tau)$ the completion of $\mathcal A$
for the inner product $\langle x,y\rangle=\tau(y^*x)$ and write
$\|x\|_{2,\tau}=\tau(x^*x)^{1/2}$.
For a nonzero projection $p\in\mathcal A$, the corner $p\mathcal A p$
has unit $p$ and normalized trace $\tau_p(x)=\tau(x)/\tau(p)$.

The canonical trace on $\mathcal L(G)$ is
$\tau_G(x)=\langle x\delta_e,\delta_e\rangle$.
Via $x\mapsto x\delta_e$, we identify $L^2(\mathcal L(G),\tau_G)$
with $\ell^2(G)$ and left multiplication with the given action of
$\mathcal L(G)$.

In $(\mathcal A,\tau)$ a unitary $u$ is a \emph{Haar unitary} if
$\tau(u^n)=0$ for every $n\in\Z\setminus\{0\}$. Two unitaries $u,v$
are \emph{free Haar unitaries} if
\[
 \tau(w(u,v))=0\qquad(w\in\mathbb F_2\setminus\{e\}),
\]
where $w(u,v)$ is obtained by substituting $u,v$ for the two free
generators. Then
$\langle w(u,v),w'(u,v)\rangle=\mathbf 1_{\{w'\}}(w)$.
Since the span of the words is weakly dense in $W^*(u,v)$, they
form an orthonormal basis of $L^2(W^*(u,v),\tau)$. The unitary
$\delta_w\mapsto w(u,v)$ intertwines the left regular representation
with left multiplication. Thus $u,v$ generate a copy of
$\mathcal L(\mathbb F_2)$. Conversely, the canonical generators of
any unital copy of $\mathcal L(\mathbb F_2)$ are free Haar unitaries
by uniqueness of the normal tracial state.

For $d\ge1$, let $1_d$ and $\tr_d$ denote the identity and the normalized
trace on $M_d(\C)$, respectively. On
$M_d(\mathcal L(G))=M_d(\C)\vtensor\mathcal L(G)$ we use the trace
$\tr_d\otimes\tau_G$.

\subsection{Thompson's group}\label{ss:dyadic}
Thompson's group $F$ consists of the increasing piecewise linear
homeomorphisms of $[0,1]$ with finitely many breakpoints in $\Z[1/2]$
and slopes in $2^\Z$ \cite[\S1]{CFP96}. Here
$\Z[1/2]=\{k2^{-m}:k,m\in\Z,\ m\ge0\}$ is the ring of dyadic rationals.
The group $F$ acts on $D=\Z[1/2]\cap(0,1)$ by $g\cdot t=g(t)$.

A \emph{standard dyadic interval} is an interval
$[i2^{-m},(i+1)2^{-m}]$, where $m\ge0$ and $0\le i<2^m$ are integers.
A \emph{dyadic partition} of $[0,1]$ is a finite collection of standard
dyadic intervals that cover $[0,1]$ and have pairwise disjoint interiors.
Every dyadic partition arises by successive bisections of $[0,1]$.
The intervals in the partition are the leaves of a finite rooted binary tree
\cite[pp.~219--220]{CFP96}. Any two dyadic partitions admit a common
dyadic refinement.

For $g\in F$, a \emph{source partition} is a dyadic partition
$\mathfrak P$ such that $g$ maps each $J\in\mathfrak P$ affinely onto
a standard dyadic interval. The intervals $gJ$ form the corresponding
\emph{target partition}. Bisecting $J$ corresponds to bisecting $gJ$.
By \cite[Lemma~2.2]{CFP96}, every $g\in F$ admits a source partition.

For $K\le F$ and $A\subseteq[0,1]$, the pointwise stabilizer of $A$ in
$K$ is
\[
 K[A]=\{g\in K:g(t)=t\text{ for all }t\in A\}.
\]
For $t\in[0,1]$, we abbreviate $K[\{t\}]$ to $K[t]$.

The support of $g\in F$ is
\[
 \supp g=\overline{\{t\in [0,1]:g(t)\ne t\}},
\]
where the closure is taken in $[0,1]$. Let $\mathfrak U$ be the family
of finite unions of intervals $(a,b)$
with $a,b\in\Z[1/2]\cap[0,1]$ and $a<b$, including $\varnothing$
and $(0,1)$. For $U\in\mathfrak U$, let
\[
 F(U)=\{g\in F:\supp g\subseteq U\}.
\]
Thus $g\in F(U)$ if and only if $g$ is the identity on a neighborhood
of $[0,1]\setminus U$.

Since $\mathcal L(F)$ is McDuff \cite[Theorem~A]{Jo}, every nonzero corner of
$M_d(\mathcal L(F))$ is isomorphic to $\mathcal L(F)$ for every $d\ge1$.

\section{Norm estimates and commuting subgroups}\label{s:estimates}

The Gram matrix of the unitaries $\varphi(h)$, $h\in B_N$, has norm
$|B_N|$.
Each column of its transpose $\mathbf t_N(\varphi)$ has norm
$\sqrt{|B_N|}$, so $\|\mathbf t_N(\varphi)\|\ge\sqrt{|B_N|}$.
Proposition~\ref{p:regular} shows that the left regular representation
of $\mathbb F_r$ attains this lower bound up to an absolute constant.
For unitaries in a nonzero corner of $M_d(\mathcal L(F))$,
Theorem~\ref{t:B} shows that transposition preserves the exponential
growth rate of the norm.

To prove Theorem~\ref{t:B}, we first replace $F$ by an arbitrary
countable discrete group $G$. In Section~\ref{ss:projections} we show
that, for a unitary representation of $G\times\mathbb F_r$, the vectors
satisfying a reduced norm estimate on $K\times\mathbb F_r$ form the
range of a projection $p_K$ for each subgroup $K\le G$.
Section~\ref{ss:trace} shows that a drop in the growth rate along a
subsequence would give a nonzero representation with $p_G=0$ in which
$1-p_H$ and $1-p_K$ are orthogonal whenever $H$ and $K$ commute
elementwise. We take $G=F$ in Section~\ref{s:points} and rule out
such a representation in Section~\ref{ss:subdivisions}.

\subsection{The left regular representation of the free group}\label{ss:regular}
Fix a free basis of $\mathbb F_r$, where $2\le r<\infty$, and put
$q=2r-1$. Write $|h|$ for the length of the reduced word for $h$ in
the chosen generators and their inverses. For $n\ge0$, let
\[
 B_n=\{h\in\mathbb F_r:|h|\le n\},\qquad
 \partial B_n=\{h\in\mathbb F_r:|h|=n\}.
\]
There are $q+1$ choices for the first letter and $q$ for each
subsequent letter. Thus $|\partial B_n|=(q+1)q^{n-1}$ for $n\ge1$
and $|B_n|=1+(q+1)(q^n-1)/(q-1)$ for $n\ge0$.

Let $\mathcal A$ be a nonzero unital $C^*$-algebra with unitary group
$\mathrm U(\mathcal A)=\{u\in\mathcal A:u^*u=uu^*=1\}$. For $N\ge0$,
write $M_{B_N}(\mathcal A)$ for the matrices over $\mathcal A$ indexed
by $B_N\times B_N$. A faithful representation of $\mathcal A$ on
$\mathscr K$ realizes the matrix norm as the operator norm on
$\ell^2(B_N)\otimes\mathscr K$.

Let $\varphi:\mathbb F_r\to\mathrm U(\mathcal A)$ be a group homomorphism.
For the row $\mathbf w=[\varphi(h)]_{h\in B_N}$, the Gram matrix
$\mathbf w^*\mathbf w$ has norm $|B_N|$ since $\mathbf w\mathbf w^*=|B_N|1$.
Interchanging the row and column indices without taking adjoints gives
the matrix $\mathbf t_N(\varphi)\in M_{B_N}(\mathcal A)$ defined by
\begin{equation}\label{eq:B}
 (\mathbf t_N(\varphi))_{k,h}=(\mathbf w^*\mathbf w)_{h,k}
 =\varphi(h)^*\varphi(k)=\varphi(h^{-1}k)
 \qquad(k,h\in B_N).
\end{equation}
We have
\begin{equation}\label{eq:elementary}
 \sqrt{|B_N|}\le \|\mathbf t_N(\varphi)\|\le |B_N|.
\end{equation}
Since all entries of $\mathbf t_N(\varphi)$ are unitaries, each column
has norm $\sqrt{|B_N|}$. Applying Cauchy--Schwarz to each row and
summing the squared norms gives the upper bound.

For a scalar function $f$ supported on a sphere of radius $n$ in
$\mathbb F_r$, Haagerup \cite[Lemma~1.4]{Haa} proved that
$\|\lambda_{\mathbb F_r}(f)\|\le(n+1)\|f\|_2$.
Buchholz \cite[Theorem~2.8]{Buc} obtained an operator-valued version
in terms of the norms of the coefficient matrices formed by splitting
each word into a prefix and a suffix.

For the matrix $\mathbf t_N(\lambda_{\mathbb F_r})$, the natural
decomposition by word length is
$\mathbf t_N(\lambda_{\mathbb F_r})=\sum_{n=0}^{2N}\mathbf t^{(n)}$,
where $\mathbf t^{(n)}$ retains only the entries with $|h^{-1}k|=n$.
Buchholz's inequality applies to each $\mathbf t^{(n)}$, since its
matrix coefficients are supported on $\partial B_n$. Even summing
the exact norms of these operators cannot give a bound of the form
$Cq^{N/2}$ with $C$ independent of $N$. Indeed, for $N\le n\le 2N$,
fix $k$ of length $n-N$. At least $q^N$ words $h$ of length $N$
satisfy $|h^{-1}k|=n$, since cancellation occurs only if $h$ and $k$
start with the same letter. Row $k$ of $\mathbf t^{(n)}$ therefore
contains at least $q^N$ unitaries and has norm at least $q^{N/2}$.
Hence
\[
 \sum_{n=0}^{2N}\|\mathbf t^{(n)}\|\ge (N+1)q^{N/2}.
\]
By treating the lengths together and counting overlapping occurrences
of a word, we obtain a bound for the whole matrix with a constant
independent of $N$ and $r$.

\begin{samepage}
\begin{proposition}\label{p:regular}
For the left regular representation of $\mathbb F_r$, we have
\[
 \sqrt{|B_N|}\le\|\mathbf t_N(\lambda_{\mathbb F_r})\|\le 80q^{N/2}
 \quad(N\ge0),
\]
and
\[
\lim_{N\to\infty}\|\mathbf t_N(\lambda_{\mathbb F_r})\|^{1/N}=\sqrt q.
\]
\end{proposition}
\end{samepage}

\begin{proof}
By \eqref{eq:elementary} and $|B_N|^{1/N}\to q$, only the upper
bound remains to be proved.

Let $\mathbf t=\mathbf t_N(\lambda_{\mathbb F_r})$ act on $\ell^2(B_N\times\mathbb F_r)$.
The entry of $\mathbf t$ in row $(k,w')$ and column $(h,w)$ is $1$ if
\begin{equation}\label{eq:edge}
 w'=h^{-1}kw
\end{equation}
and $0$ otherwise. Write $h=ab$ and $k=ac$, where $a$ is the longest
common prefix of the reduced words for $h$ and $k$. Then $b^{-1}c$
is reduced. We allow the empty word.

Let $\mathbf x$ be the matrix obtained from $\mathbf t$ by keeping only the entries
for which $c$ cancels completely in $cw$. Each row and each column
of $\mathbf t$ has sum $|B_N|$, so $\mathbf x$ is bounded. Suppose
\eqref{eq:edge} holds and $c$ does not cancel completely in $cw$.
Then the first letter of $c$ survives, so $w'$ begins with $b^{-1}$.
Hence $b$ cancels completely in $bw'$ in the reverse equality
$w=c^{-1}bw'$. We obtain
\[
 |\mathbf t\xi|\le (\mathbf x+\mathbf x^*)|\xi|\qquad(\xi\in\ell^2(B_N\times\mathbb F_r)),
\]
where the inequality holds coordinatewise. In particular, $\|\mathbf t\|\le2\|\mathbf x\|$.

For a fixed column $(h,w)$ of $\mathbf x$, the lengths $|a|$ and $|c|$ determine
the prefixes $a$ of $h$ and $c^{-1}$ of $w$, and hence the row $(k,w')$.
Since $|a|+|c|\le N$, each column sum is at most $(N+1)(N+2)/2$.
The Schur test gives
\[
 \|\mathbf t\|\le\sqrt{2(N+1)(N+2)|B_N|}.
\]
Together with \eqref{eq:elementary}, the Schur bound gives the growth
rate $\sqrt q$ needed for Theorem~\ref{t:A}. To remove the factor of
order $N+1$, we count overlapping occurrences of a word in $w$.

For each nonzero entry of $\mathbf x$, write
\begin{equation}\label{eq:cancellation}
 b=uv,\qquad w=c^{-1}uz,\qquad w'=v^{-1}z,
\end{equation}
where all three concatenations are reduced. The words $u,v,z$ are
unique since $u$ is the longest common prefix of $b$ and the word
obtained from $w$ by deleting $c^{-1}$. For $0\le i\le m$ and
$\ell+m\le N$, let $\mathbf x_{\ell,m,i}$ be the matrix obtained
from $\mathbf x$ by keeping the entries with
\[
 |a|=\ell,\qquad |b|=m,\qquad |u|=i.
\]

Fix $\mathbf y=\mathbf x_{\ell,m,i}$. We estimate the row sums of $\mathbf y\mathbf y^*$. In a nonzero
row $(k,w')$ of $\mathbf y$, the first $\ell$ letters of $k$ give $a$ and the
remaining letters give $c$. Similarly, the first $m-i$ letters of $w'$
give $v^{-1}$ and the remaining letters give $z$. By
\eqref{eq:cancellation}, distinct columns meeting row $(k,w')$
correspond to distinct words $u\in\partial B_i$.

In a nonzero column $(h,w)$ of $\mathbf y$, the word $h$ determines
$a,b,u,v$. Each length $j=|c|\le N-\ell$ gives at most one nonzero
entry, since $c^{-1}$ must be the prefix of $w$ of length $j$.
Suppose $i\ge1$. For every nonzero entry, $u$ occurs in $w$ at
position $j+1$. Let $j_0+1$ be the first position at which $u$ occurs
in $w$, even if $j_0$ gives no entry of $\mathbf y$. The nonzero entries
in column $(h,w)$ have distinct shifts $s=j-j_0$, with $0\le s\le N$.

The row sum of $\mathbf y\mathbf y^*$ at $(k,w')$ counts the nonzero
entries in all columns of $\mathbf y$ meeting row $(k,w')$.
Each such entry is determined by $(u,s)$. Indeed, $u$ determines the
column, hence $j_0$, and $j=j_0+s$ determines the entry in that column.
For $s=0$ or $i\le s\le N$, at most $|\partial B_i|$ entries have
shift $s$. For $1\le s<i$, the occurrences of $u$ at positions
$j_0+1$ and $j+1$ overlap. Writing $u=u_1\cdots u_i$, we have
\[
 u_\nu=u_{\nu+s}\qquad(1\le\nu\le i-s).
\]
Thus the first $s$ letters determine $u$, so at most $|\partial B_s|$
entries have shift $s$. Since $\mathbf y\mathbf y^*$ is symmetric with
nonnegative entries, we obtain
\begin{align}
 \|\mathbf y\|^2
 &\le (N-i+2)|\partial B_i|+\sum_{s=1}^{i-1}|\partial B_s|\notag\\
 &\le \tfrac43(N-i+2)q^i+\tfrac23q^i
 =\tfrac23\big(5+2(N-i)\big)q^i .\label{eq:piecebound}
\end{align}
Here we used $|\partial B_s|=(q+1)q^{s-1}$ for $s\ge1$ and $q\ge3$.
For $i=0$, \eqref{eq:piecebound} follows since each row of $\mathbf y$
has at most one nonzero entry and each column has at most $N+1$.

For fixed $i$ there are $(N-i+1)(N-i+2)/2$ pairs $(\ell,m)$. Let
$\gamma=3^{-1/2}$. Taking square roots in \eqref{eq:piecebound}, summing
and reindexing by $j=N-i$, we obtain
\[
 \|\mathbf t\|\le2\sum_{\ell,m,i}\|\mathbf x_{\ell,m,i}\|
 \le \sqrt{2/3}\,q^{N/2}\sum_{j\ge0}(j+1)(j+2)\sqrt{5+2j}\,\gamma^j.
\]
Let $f(t)=\sum_{j\ge0}(j+1)(j+2)t^j=2(1-t)^{-3}$ for $|t|<1$. By the
Cauchy--Schwarz inequality, the coefficient of $q^{N/2}$ is at most
\[
 \sqrt{\tfrac23 f(\gamma)\big(5f(\gamma)+2\gamma f'(\gamma)\big)}
 =\frac{2}{(1-\gamma)^3}
   \sqrt{\tfrac23\left(5+\frac{6\gamma}{1-\gamma}\right)}<80.\qedhere
\]
\end{proof}

\subsection{Representations of \texorpdfstring{$G\times\mathbb F_r$}{G × F\textunderscore r}}\label{ss:projections}
Let $G$ be a countable discrete group. For unitaries $\varphi(h)$
in a corner $pM_d(\mathcal L(G))p$, right multiplication by
$\varphi(h)^*$ on $L^2(M_d(\mathcal L(G)))p$ commutes with left
multiplication by the group unitaries of $G$. Before studying this
representation of $G\times\mathbb F_r$ in Section~\ref{ss:trace},
we establish some properties common to all unitary representations
of the product group.

Let $\sigma$ be any unitary representation of $G\times\mathbb F_r$
on a Hilbert space $\mathscr H$. For $g\in G$ and $b\in\mathbb F_r$, write
$u_g=\sigma(g,e)$ and $v_b=\sigma(e,b)$, so that
$\sigma(g,b)=u_gv_b=v_bu_g$.
For $K\le G$ and $x\in\C[K\times\mathbb F_r]$, we write $\|x\|$ for
the norm of $x$ in $\Cr(K\times\mathbb F_r)$ and $\deg x$ for the least
integer $n\ge0$ such that $\supp x\subseteq K\times B_n$.
Fix $\alpha>1$ and let $\mathscr H_K^\sigma$ consist of the vectors
$\xi\in\mathscr H$ satisfying
\begin{equation}\label{eq:test}
 \|\sigma(x)\xi\|\le\alpha^n\|x\|\,\|\xi\|
 \qquad(x\in\C[K\times\mathbb F_r],\ \deg x\le n,\ n\ge0).
\end{equation}
We write $\mathscr H_K$ for $\mathscr H_K^\sigma$ when the representation
is fixed. For a unitary representation $\rho$ of $K\times\mathbb F_r$,
$\mathscr H_K^\rho$ is defined by \eqref{eq:test} with $\rho$ in place of $\sigma$.

For a single operator $T$, the vectors satisfying
$\|T\xi\|\le c\|\xi\|$ need not form a linear subspace.
Here we can apply \eqref{eq:test} to every power of $x^*x$.
Lemma~\ref{l:space} uses this observation to identify $\mathscr H_K$
as the range of a central projection.

\begin{lemma}\label{l:space}
For every $K\le G$, the set $\mathscr H_K$ is a closed linear subspace
of $\mathscr H$. The orthogonal projection $p_K=p_K^\sigma$ onto
$\mathscr H_K$ belongs to the center of $\sigma(K\times\mathbb F_r)''$.
The projections $p_K$ have the following properties.
\begin{enumerate}
\item\label{it:order} If $H\le K\le G$, then $p_K\le p_H$.
\item\label{it:conj} For every $g\in G$ and $K\le G$, we have
$u_gp_Ku_g^*=p_{gKg^{-1}}$.
\item\label{it:union} If $(K_i)$ is increasing with union $K$, then
$p_K=\bigwedge_i p_{K_i}$.
\end{enumerate}
\end{lemma}

\begin{proof}
We first show that $\mathscr H_K$ is the range of the projection
\begin{equation}\label{eq:meet}
 \bigwedge_{\substack{x\in\C[K\times\mathbb F_r],\,\|x\|\le1\\
                        n\ge0,\,\deg x\le n}}
 \mathbf 1_{[0,\alpha^n]}(|\sigma(x)|).
\end{equation}
By scaling, every vector in the range of the projection in \eqref{eq:meet} satisfies \eqref{eq:test}.
Conversely, let $\xi\in\mathscr H_K$ and fix $x,n$ as in \eqref{eq:meet}.
For $j\ge1$ we have $\deg (x^*x)^j\le2nj$ and $\|(x^*x)^j\|\le1$.
Applying \eqref{eq:test} to $(x^*x)^j$, we obtain
\[
 \|\,|\sigma(x)|^{2j}\xi\|\le\alpha^{2nj}\|\xi\|.
\]
Hence for every $\epsilon>0$,
\[
 \|\mathbf 1_{[\alpha^n+\epsilon,\infty)}(|\sigma(x)|)\xi\|
 \le\left(\frac{\alpha^n}{\alpha^n+\epsilon}\right)^{2j}\|\xi\|
 \longrightarrow0.
\]
Hence $\mathbf 1_{[0,\alpha^n]}(|\sigma(x)|)\xi=\xi$ for every admissible
$x,n$. Thus $\mathscr H_K$ is the range of the projection in \eqref{eq:meet}.
In particular, $\mathscr H_K$ is closed and $p_K\in\sigma(K\times\mathbb F_r)''$.

For $(k,b)\in K\times\mathbb F_r$, applying \eqref{eq:test} to
$(x^*x)^j\delta_{(k,b)}$ gives
\[
 \|\,|\sigma(x)|^{2j}\sigma(k,b)\xi\|\le\alpha^{2nj+|b|}\|\xi\|.
\]
Since $\alpha^{|b|}$ is independent of $j$, the spectral estimate gives
$\sigma(k,b)\xi\in\mathscr H_K$. Replacing $(k,b)$ by $(k,b)^{-1}$
gives the reverse inclusion. Thus $\sigma(k,b)\mathscr H_K=\mathscr H_K$
and $p_K$ is central in $\sigma(K\times\mathbb F_r)''$.

For \textup{(\ref{it:order})}, restricting the test elements in
\eqref{eq:test} to $\C[H\times\mathbb F_r]$ gives
$\mathscr H_K\subseteq\mathscr H_H$.

For \textup{(\ref{it:conj})}, conjugation by $(g,e)$ maps
$\C[K\times\mathbb F_r]$ onto $\C[gKg^{-1}\times\mathbb F_r]$.
For $x\in\C[K\times\mathbb F_r]$ and
$y=\delta_{(g,e)}x\delta_{(g^{-1},e)}$, we have
\[
 \|y\|=\|x\|,\qquad \deg y=\deg x,\qquad
 \sigma(y)u_g\xi=u_g\sigma(x)\xi.
\]
Thus \eqref{eq:test} gives $u_g\mathscr H_K=\mathscr H_{gKg^{-1}}$.

For \textup{(\ref{it:union})}, finite support gives
$\C[K\times\mathbb F_r]=\bigcup_i\C[K_i\times\mathbb F_r]$.
Hence $\mathscr H_K=\bigcap_i\mathscr H_{K_i}$.
\end{proof}

By Lemma~\ref{l:space}(\ref{it:order}), the estimate \eqref{eq:test}
passes from a group to each of its subgroups. For the converse
direction we shall use matrix coefficients extended by zero.
Let $H\le K$. For $y\in\C[K\times\mathbb F_r]$, denote by
$y_H\in\C[H\times\mathbb F_r]$ the restriction of $y$ to $H\times\mathbb F_r$.
The compression of $\lambda_{K\times\mathbb F_r}(y)$ to
$\ell^2(H\times\mathbb F_r)$ is $\lambda_{H\times\mathbb F_r}(y_H)$.
Hence $\|y_H\|\le\|y\|$. Also, $\deg y_H\le n$ whenever $\deg y\le n$.

\begin{lemma}\label{l:extend}
Let $\rho$ be a unitary representation of $K\times\mathbb F_r$ on
a Hilbert space $\mathscr H^\rho$ and let $\zeta\in\mathscr H^\rho$.
Suppose that for every
$x\in\C[K\times\mathbb F_r]$ there are finitely many subgroups $H_i\le K$
and vectors $\xi_i\in\mathscr H_{H_i}^\sigma$ such that, for $y=x^*x$,
\begin{equation}\label{eq:transfer}
 \langle\rho(y)\zeta,\zeta\rangle
 =\sum_i\langle\sigma(y_{H_i})\xi_i,\xi_i\rangle,\qquad
 \sum_i\|\xi_i\|^2=\|\zeta\|^2.
\end{equation}
Then $\zeta\in\mathscr H_K^\rho$.
\end{lemma}

\begin{proof}
Let $\deg x\le n$. Since $\deg y_{H_i}\le2n$, we obtain from
\eqref{eq:transfer} and \eqref{eq:test}
\begin{align*}
 \|\rho(x)\zeta\|^2
 &\le\sum_i\|\sigma(y_{H_i})\xi_i\|\,\|\xi_i\|\\
 &\le\alpha^{2n}\sum_i\|y_{H_i}\|\,\|\xi_i\|^2
 \le\alpha^{2n}\|x\|^2\|\zeta\|^2.\qedhere
\end{align*}
\end{proof}

In Lemma~\ref{l:extend} the subgroups $H_i$ and the vectors $\xi_i$
may depend on $x$. In particular, the lemma applies if, for some
$H\le K$ and $\xi\in\mathscr H_H^\sigma$, the coefficient
$\langle\rho(\,\cdot\,)\zeta,\zeta\rangle$ is the extension by zero
of $\langle\sigma(\,\cdot\,)\xi,\xi\rangle$ from $H\times\mathbb F_r$
to $K\times\mathbb F_r$. Evaluating at $(e,e)$ gives $\|\zeta\|=\|\xi\|$.

When $H$ is normal in $K$ and $K/H$ is amenable, we can now reverse
the inclusion $\mathscr H_K\subseteq\mathscr H_H$.

\begin{lemma}\label{l:quot}
Let $H$ be a normal subgroup of $K$. If $K/H$ is amenable, then
$p_H=p_K$.
\end{lemma}

\begin{proof}
For $g\in K$, Lemma~\ref{l:space}(\ref{it:conj}) gives
$u_gp_Hu_g^*=p_{gHg^{-1}}=p_H$. Since $p_H$ also commutes with every
$v_b$, $\mathscr H_H$ is invariant under $\sigma(K\times\mathbb F_r)$.
Let $\rho$ be the unitary representation of $K\times\mathbb F_r$ on
$\mathscr H_H\otimes\ell^2(K/H)$ given by
\[
 \rho(g,b)=\sigma(g,b)|_{\mathscr H_H}\otimes\lambda_{K/H}(gH).
\]
For $\xi\in\mathscr H_H$ and $a\in K/H$, we have
\[
 \langle\rho(g,b)(\xi\otimes\delta_a),\xi\otimes\delta_a\rangle
 =\mathbf 1_H(g)\langle\sigma(g,b)\xi,\xi\rangle.
\]
By Lemma~\ref{l:extend}, $\xi\otimes\delta_a\in\mathscr H_K^\rho$.
By closedness and linearity,
$\mathscr H_K^\rho=\mathscr H_H\otimes\ell^2(K/H)$.

By amenability of $K/H$, there is a sequence of almost invariant unit
vectors $(\eta_i)$ for $\lambda_{K/H}$. For $\xi\in\mathscr H_H$ and
$x\in\C[K\times\mathbb F_r]$ we have
\[
 \|\rho(x)(\xi\otimes\eta_i)-\sigma(x)\xi\otimes\eta_i\|\longrightarrow0.
\]
If $\deg x\le n$, then
$\|\sigma(x)\xi\|=\lim_i\|\rho(x)(\xi\otimes\eta_i)\|
\le\alpha^n\|x\|\,\|\xi\|$. Thus $\mathscr H_H\subseteq\mathscr H_K$.
The reverse inclusion follows from Lemma~\ref{l:space}(\ref{it:order}).
\end{proof}

\subsection{A trace estimate for commuting subgroups}\label{ss:trace}
We now relate the growth of $\|\mathbf t_N(\varphi)\|$ to the
projections of Section~\ref{ss:projections}. A trace estimate for
commuting subgroups will give the orthogonality relation
\eqref{eq:disjoint} whenever the growth rate drops below $q$ along
a subsequence.

Fix $d\ge1$, put $\mathcal N=M_d(\mathcal L(G))$ and let
$\tau=\tr_d\otimes\tau_G$. Let $p\in\mathcal N$ be a nonzero projection
and $\varphi:\mathbb F_r\to\mathrm U(p\mathcal N p)$ a group homomorphism.
By \eqref{eq:elementary}, $\limsup_N\|\mathbf t_N(\varphi)\|^{1/N}\le q$.
If the lower limit is strictly less than $q$, we can choose
$\alpha,\beta$ and a sequence $N_i\to\infty$ such that
\begin{equation}\label{eq:choice}
 1<\beta<\alpha^2<q,\qquad \|\mathbf t_{N_i}(\varphi)\|\le\beta^{N_i}.
\end{equation}

On $\mathscr H=L^2(\mathcal N,\tau)p$, let $\pi$ be the representation
of $\mathcal N$ by left multiplication. For $g\in G$ and $b\in\mathbb F_r$,
define unitaries $u_g$ and $v_b$ on $\mathscr H$ by
\[
 u_g=\pi(1_d\otimes\lambda_G(g)),\qquad
 v_b\xi=\xi\varphi(b)^*\quad(\xi\in\mathscr H).
\]
Since $v_bv_c=v_{bc}$ and $u_gv_b=v_bu_g$, the formula
$\sigma(g,b)=u_gv_b$ defines a unitary representation of
$G\times\mathbb F_r$.

Fix $1<\alpha<\sqrt q$ and form the projections $p_K$ of
Section~\ref{ss:projections} for $\sigma$ and $\alpha$.
By Proposition~\ref{p:global}, no nonzero vector satisfies
\eqref{eq:test} for $K=G$, regardless of the growth of the matrix
norms. Under \eqref{eq:choice}, Proposition~\ref{p:local} shows
that $\mathscr H_H^\perp\subseteq\mathscr H_K$ whenever $H,K\le G$
commute elementwise.

For the proof of Proposition~\ref{p:global} we need a bound for
convolution on a sphere with the matrix entries of $\varphi(b)$ as
coefficients. Each entry is a contraction, so pointwise domination
reduces the bound to Haagerup's scalar inequality. We use the same
bound in Proposition~\ref{p:invariant}.

\begin{theorem}[A consequence of Haagerup's inequality]\label{t:haagerup}
Let $n\ge0$ and let $(x_b)_{b\in\partial B_n}$ be contractions on a
Hilbert space $\mathscr K$. Then
\begin{equation}\label{eq:rough}
 \left\|\sum_{b\in \partial B_n}\lambda_{\mathbb F_r}(b)\otimes x_b\right\|
 \le \|\lambda_{\mathbb F_r}(\mathbf 1_{\partial B_n})\|
 \le (n+1)\sqrt{|\partial B_n|}.
\end{equation}
\end{theorem}

\begin{proof}
Identify $\ell^2(\mathbb F_r)\otimes\mathscr K$ with
$\ell^2(\mathbb F_r;\mathscr K)$. For $\xi\in\ell^2(\mathbb F_r;\mathscr K)$,
put $f(t)=\|\xi(t)\|$. For every $t\in\mathbb F_r$,
\[
 \left\|\sum_{b\in\partial B_n}x_b\xi(b^{-1}t)\right\|
 \le\sum_{b\in\partial B_n}f(b^{-1}t)
 =(\mathbf 1_{\partial B_n}*f)(t).
\]
Taking $\ell^2$-norms gives the first inequality since
$\|f\|_2=\|\xi\|$. The second follows from Haagerup's inequality
\cite[Lemma~1.4]{Haa} and $\|\mathbf 1_{\partial B_n}\|_2=\sqrt{|\partial B_n|}$.
\end{proof}

\begin{proposition}\label{p:global}
We have $p_G=0$.
\end{proposition}

\begin{proof}
By Lemma~\ref{l:space}, $p_G$ commutes with
$\pi(1_d\otimes\mathcal L(G))$ and with every $v_b$.
Since $\pi(M_d(\C)\otimes1)\subseteq\sigma(G\times\mathbb F_r)'$
and $p_G\in\sigma(G\times\mathbb F_r)''$, the projection $p_G$
commutes with $\pi(\mathcal N)$.

Suppose $p_G\ne0$. Write $\widehat p$ for $p$ viewed as a vector in
$\mathscr H$. Since $\pi(\mathcal N)\widehat p$ is dense in $\mathscr H$,
we have $\xi=p_G\widehat p\ne0$. For every $b\in\mathbb F_r$,
$\varphi(b)p\varphi(b)^*=p$, so
\[
 \pi(\varphi(b))v_b\xi=p_G\pi(\varphi(b))v_b\widehat p=p_G\widehat p=\xi.
\]
We claim that for any family of contractions $(x_b)_{b\in \partial B_n}$ in
$\mathcal L(G)$,
\begin{equation}\label{eq:kap}
 \left\|\sum_{b\in \partial B_n}\pi(1_d\otimes x_b)v_b\xi\right\|_{2,\tau}
 \le\alpha^n(n+1)\sqrt{|\partial B_n|}\,\|\xi\|_{2,\tau}.
\end{equation}
Indeed, if $x_b\in\C[G]$ for $b\in \partial B_n$, then \eqref{eq:test}
and the sphere estimate \eqref{eq:rough} give
\begin{align*}
 \left\|\sum_{b\in \partial B_n}\pi(1_d\otimes x_b)v_b\xi\right\|_{2,\tau}
 &\le\alpha^n\left\|\sum_{b\in \partial B_n}\lambda_{\mathbb F_r}(b)\otimes x_b\right\|
       \|\xi\|_{2,\tau}\\
 &\le\alpha^n(n+1)\sqrt{|\partial B_n|}\,\|\xi\|_{2,\tau}.
\end{align*}
Here we have interchanged the two factors in the left regular
representation of $G\times\mathbb F_r$.
By Kaplansky's density theorem, each $x_b$ is a strong limit of
contractions in $\Cr(G)$. Norm density and rescaling allow us to
choose the approximating contractions in $\C[G]$. The left action
of $\mathcal L(G)$ on $\mathscr H$ is the restriction of a finite
direct sum of copies of the standard action on $\ell^2(G)$.
As $\partial B_n$ is finite, \eqref{eq:kap} follows.

Write $\varphi(b)=\sum_{i,j=1}^d \mathbf e_{ij}\otimes x_{ij,b}$, where $(\mathbf e_{ij})$
are the standard matrix units of $M_d(\C)$.
Each $x_{ij,b}$ is a contraction in $\mathcal L(G)$. Applying \eqref{eq:kap}
for each $i,j$, we obtain
\begin{align*}
 |\partial B_n|\,\|\xi\|_{2,\tau}
 &=\left\|\sum_{b\in \partial B_n}\pi(\varphi(b))v_b\xi\right\|_{2,\tau}\\
 &\le\sum_{i,j=1}^d
   \left\|\sum_{b\in \partial B_n}\pi(1_d\otimes x_{ij,b})v_b\xi\right\|_{2,\tau}\\
 &\le d^2\alpha^n(n+1)\sqrt{|\partial B_n|}\,\|\xi\|_{2,\tau}.
\end{align*}
Dividing by $\sqrt{|\partial B_n|}\,\|\xi\|_{2,\tau}$ gives
$\sqrt{(q+1)q^{n-1}}\le d^2\alpha^n(n+1)$ for $n\ge1$, impossible
since $\alpha<\sqrt q$.
\end{proof}

For commuting subgroups $H$ and $K$, we can interchange the
coefficients in $\C[H]$ and $\C[K]$ in the trace pairing.
Cyclicity of the trace then puts $\varphi(h)^*\varphi(k)$ in row $k$
and column $h$, which explains the transpose in \eqref{eq:B}.

\begin{lemma}\label{l:cross}
Let $H,K\le G$ commute elementwise.
For $x\in\C[H\times\mathbb F_r]$ and $y\in\C[K\times\mathbb F_r]$ of degree
at most $N$, we have
\begin{equation}\label{eq:cross}
 \|\sigma(y)^*\sigma(x)\|\le \|\mathbf t_N(\varphi)\|\,\|x\|\,\|y\|.
\end{equation}
\end{lemma}

\begin{proof}
By homogeneity, we may assume $\|x\|,\|y\|\le1$.
Write
\[
 \sigma(x)=\sum_{h\in B_N}\pi(x_h)v_h,\qquad
 \sigma(y)=\sum_{k\in B_N}\pi(y_k)v_k,
\]
where $x_h=1_d\otimes x(\,\cdot\,,h)$ and $y_k=1_d\otimes y(\,\cdot\,,k)$.
Compressing $xx^*$ and $yy^*$ in the left regular representation
of $G\times\mathbb F_r$ to $\ell^2(G)\otimes\C\delta_e$ and applying
$a\mapsto 1_d\otimes a$ gives
\[
 \sum_{h\in B_N}x_hx_h^*\le1,\qquad \sum_{k\in B_N}y_ky_k^*\le1.
\]
Indeed, the compression retains only the terms in which the two
indices in $\mathbb F_r$ agree.

For $\xi,\eta\in\mathcal N p$, using $y_k^*x_h=x_hy_k^*$ and the
tracial property of $\tau$, we obtain
\begin{align*}
 \langle\sigma(x)\xi,\sigma(y)\eta\rangle
 &=\sum_{h,k\in B_N}\tau(\varphi(k)\eta^*y_k^*x_h\xi\varphi(h)^*)\\
 &=\sum_{h,k\in B_N}\tau(y_k^*\xi\varphi(h)^*\varphi(k)\eta^*x_h)\\
 &=\sum_{h,k\in B_N}\langle \varphi(h)^*\varphi(k)\eta^*x_h,\xi^*y_k\rangle\\
 &=\big\langle\mathbf t_N(\varphi)(\eta^*x_h)_{h\in B_N},
                 (\xi^*y_k)_{k\in B_N}\big\rangle.
\end{align*}
In the last line both $\eta^*x_h$ and $\xi^*y_k$ belong to
$pL^2(\mathcal N,\tau)$, on which $p\mathcal N p$ acts by left
multiplication. The coefficient from input $h$ to output $k$ is
$\varphi(h)^*\varphi(k)$, as in \eqref{eq:B}. Moreover,
\[
 \sum_h\|\eta^*x_h\|_{2,\tau}^2
 =\tau\left(\eta\eta^*\sum_h x_hx_h^*\right)\le\|\eta\|_{2,\tau}^2,\qquad
 \sum_k\|\xi^*y_k\|_{2,\tau}^2\le\|\xi\|_{2,\tau}^2.
\]
Consequently,
\[
 |\langle\sigma(x)\xi,\sigma(y)\eta\rangle|
 \le \|\mathbf t_N(\varphi)\|\,\|\eta\|_{2,\tau}\|\xi\|_{2,\tau}.
\]
Since $\mathcal N p$ is dense in $\mathscr H$, the estimate holds for all
$\xi,\eta\in\mathscr H$.
\end{proof}

We apply Lemma~\ref{l:cross} to powers of $x^*x$ and $y^*y$ chosen
so that both degrees are bounded by the same radius $N_i$ in
\eqref{eq:choice}.

\begin{proposition}\label{p:local}
Assume \eqref{eq:choice}. If $H,K\le G$ commute elementwise, then
\begin{equation}\label{eq:disjoint}
 (1-p_H)(1-p_K)=0.
\end{equation}
\end{proposition}

\begin{proof}
Let $x,y$ be as in Lemma~\ref{l:cross}, with $\|x\|,\|y\|\le1$,
$\deg x\le n$ and $\deg y\le m$. Consider the spectral projections
\[
 f_{x,n}=\mathbf 1_{(\alpha^n,\infty)}(|\sigma(x)|),\qquad
 f_{y,m}=\mathbf 1_{(\alpha^m,\infty)}(|\sigma(y)|).
\]
By \eqref{eq:meet}, the supremum of the $f_{x,n}$ over all admissible
$x,n$ is $1-p_H$. Similarly, the supremum of the $f_{y,m}$ is $1-p_K$.
Thus \eqref{eq:disjoint} follows once we show $f_{y,m}f_{x,n}=0$.

If $n=0$, then $\|\sigma(x)\|\le1$ since the left action of $G$ on $\mathscr H$
is a restriction of a multiple of $\lambda_G$. Hence $f_{x,n}=0$.
Similarly, $f_{y,m}=0$ if $m=0$. Suppose $n,m\ge1$ and set
\[
 k_i=\left\lfloor\frac{N_i}{2mn}\right\rfloor,\quad
 s_i=2mnk_i,\qquad x_i=(x^*x)^{mk_i},\quad y_i=(y^*y)^{nk_i}.
\]
Then $\|x_i\|,\|y_i\|\le1$ and $\deg x_i,\deg y_i\le s_i$.
On $f_{x,n}\mathscr H$, the operator $\sigma(x_i)=|\sigma(x)|^{2mk_i}$
has an inverse of norm at most $\alpha^{-s_i}$. Let $w_{x,i}$ agree with
the inverse on $f_{x,n}\mathscr H$ and vanish on $(1-f_{x,n})\mathscr H$.
Define $w_{y,i}$ similarly for $\sigma(y_i)$ and $f_{y,m}$.
Then $\|w_{y,i}\|\le\alpha^{-s_i}$ and
\[
 f_{y,m}f_{x,n}=w_{y,i}\sigma(y_i)^*\sigma(x_i)w_{x,i}.
\]
As $B_{s_i}\subseteq B_{N_i}$, $\mathbf t_{s_i}(\varphi)$ is a compression of
$\mathbf t_{N_i}(\varphi)$. By Lemma~\ref{l:cross}, \eqref{eq:choice} and
$0\le N_i-s_i<2mn$, we have
\[
 \|f_{y,m}f_{x,n}\|
 \le\alpha^{-2s_i}\|\mathbf t_{s_i}(\varphi)\|
 \le\alpha^{4mn}(\beta/\alpha^2)^{N_i}\longrightarrow0.\qedhere
\]
\end{proof}

\section{Point stabilizers and the joint spectrum}\label{s:points}

We now take $G=F$. If Theorem~\ref{t:B} failed, we could choose
$\alpha,\beta$ and $(N_i)$ as in \eqref{eq:choice}. For the representation
of $F\times\mathbb F_r$ in Section~\ref{ss:trace},
Propositions~\ref{p:global} and~\ref{p:local} would then give
\[
 p_F=0,\qquad (1-p_H)(1-p_K)=0
 \quad\text{whenever }H,K\le F\text{ commute elementwise}.
\]
The two conditions are incompatible on a nonzero separable Hilbert
space. Indeed, Theorem~\ref{t:geom} shows that the orthogonality
condition alone forces $p_F=1$.

Let $\sigma$ be any unitary representation of $F\times\mathbb F_r$
on a separable Hilbert space $\mathscr H$, and fix $\alpha>1$.
As in Section~\ref{ss:projections}, write $u_g=\sigma(g,e)$,
$v_b=\sigma(e,b)$ and let $p_K$ be the projection onto the space
of vectors satisfying \eqref{eq:test} for $K\le F$.

\begin{theorem}\label{t:geom}
Suppose that $(1-p_H)(1-p_K)=0$ for every pair of subgroups
$H,K\le F$ which commute elementwise. Then $p_F=1$.
\end{theorem}

Disjoint open sets $U,V\in\mathfrak U$ give commuting subgroups
$F(U)$ and $F(V)$. We first show that the projections $p_{F(U)}$ and
$p_{F(V)}$ commute even when $U$ and $V$ overlap. On the joint spectrum
we then construct an $F$-equivariant sequence of points in $[0,1]$.
Our main conclusion in this section is \eqref{eq:infhit}. For almost
every point of the spectrum, each $U$ for which $p_{F(U)}$ takes the
value zero contains infinitely many distinct points of the sequence.
In Section~\ref{ss:subdivisions} we use these points to prove
Theorem~\ref{t:geom}.

\subsection{Pointwise stabilizers}
Let $U,V\in\mathfrak U$ and let $A$ consist of the endpoints of
the components of $V$. Every element of $F(U)[A]$ preserves $V$
and hence normalizes $F(V)$.
To prove that $p_{F(U)}$ and $p_{F(V)}$ commute, it therefore
suffices to show that $p_{F(U)[A]}=p_{F(U)}$
(see Lemma~\ref{l:comm}). More generally, Corollary~\ref{c:points}
shows that $p_{K[A]}=p_K$ for every $K\le F$ and every finite
$A\subseteq[0,1]$, without any orthogonality assumption.

The following lemma passes the estimate from the pointwise
stabilizers of dyadic intervals to $K$. It also applies to the
points selected in Section~\ref{ss:selection}, as we shall see in
Lemma~\ref{l:finite}.

\begin{lemma}\label{l:affine}
Let $K\le F$. For each $t\in[0,1]$, let $r_t$ be an orthogonal projection
on $\mathscr H$. Suppose $r_s\le r_t$ for $s\le t$ and
\[
 r_tv_b=v_br_t,\qquad u_gr_tu_g^*=r_{g(t)}
 \qquad(g\in K,\ b\in\mathbb F_r,\ t\in [0,1]).
\]
If $r_t-r_s\le p_{K[J]}$ for every standard dyadic interval $J=[s,t]$,
then $r_1-r_0\le p_K$.
\end{lemma}

\begin{proof}
For $J=[s,t]\subseteq[0,1]$, put $d_J=r_t-r_s$.
For $s<c<t$ we have
\[
 d_{[s,t]}=d_{[s,c]}+d_{[c,t]},\qquad
 d_{[s,c]}d_{[c,t]}=0.
\]
In particular, the argument below does not require continuity of
$t\mapsto r_t$.

Let $\mathrm{Aff}_2$ be the discrete group of affine maps
$t\mapsto 2^jt+a$ with $j\in\Z$ and $a\in\Z[1/2]$. For $g\in K$,
choose a source partition $\mathfrak P$ as in Section~\ref{ss:dyadic},
so that $g$ maps each $J\in\mathfrak P$ affinely onto a standard
dyadic interval.
For $J\in\mathfrak P$, let $\gamma(g,J)\in\mathrm{Aff}_2$ be the
affine extension of $g|_J$ to the real line. On
$d_{[0,1]}\mathscr H\otimes\ell^2(\mathrm{Aff}_2)$ define
\[
 \widetilde u_g=\sum_{J\in\mathfrak P} u_gd_J\otimes
      \lambda_{\mathrm{Aff}_2}(\gamma(g,J)),\qquad
 \widetilde v_b=v_b\otimes1.
\]
If $J$ is bisected into $J_1$ and $J_2$, then
\[
 d_J=d_{J_1}+d_{J_2},\qquad
 \gamma(g,J_i)=\gamma(g,J)\quad(i=1,2).
\]
Passing to a common refinement shows that $\widetilde u_g$ is
independent of $\mathfrak P$. The intervals $gJ$ form a source
partition for $g^{-1}$. Since $d_{gJ}=u_gd_Ju_g^*$ and
$\gamma(g^{-1},gJ)=\gamma(g,J)^{-1}$, we have
$\widetilde u_{g^{-1}}=\widetilde u_g^*$.

For $g,h\in K$, refine a source partition $\mathfrak P$ for $h$
so that $h\mathfrak P$ is a source partition for $g$. For
$I,J\in\mathfrak P$,
\[
 d_{hI}u_hd_J=u_hd_Id_J=\mathbf 1_{\{I\}}(J)\,u_hd_J.
\]
Hence
\begin{align*}
 \widetilde u_g\widetilde u_h
 &=\sum_{J\in\mathfrak P}u_{gh}d_J\otimes
 \lambda_{\mathrm{Aff}_2}\bigl(\gamma(g,hJ)\gamma(h,J)\bigr)\\
 &=\sum_{J\in\mathfrak P}u_{gh}d_J\otimes
 \lambda_{\mathrm{Aff}_2}\bigl(\gamma(gh,J)\bigr)=\widetilde u_{gh}.
\end{align*}
As $\widetilde u_e=1$ and each $v_b$ commutes with $u_g$ and $d_J$,
$\rho(g,b)=\widetilde u_g\widetilde v_b$ defines a unitary
representation of $K\times\mathbb F_r$.

Let $\xi\in d_{[0,1]}\mathscr H$, $a\in\mathrm{Aff}_2$ and $x\in\C[K\times\mathbb F_r]$.
With $y=x^*x$, choose a common source partition $\mathfrak P$ for
all $g$ occurring in the first coordinate of the support of $y$.
For $(g,b)$ in the support of $y$ we have
\begin{align*}
 &\langle\rho(g,b)(\xi\otimes\delta_a),\xi\otimes\delta_a\rangle\\
 &\quad=\sum_{J\in\mathfrak P}
 \mathbf 1_{\{\gamma(g,J)a=a\}}\langle u_gv_bd_J\xi,\xi\rangle\\
 &\quad=\sum_{\substack{J\in\mathfrak P\\g\in K[J]}}
 \langle u_gv_bd_J\xi,d_J\xi\rangle.
\end{align*}
Indeed, $\gamma(g,J)a=a$ if and only if $g\in K[J]$, and $u_g$
commutes with $d_J$ for every $g\in K[J]$. Therefore
\[
 \langle\rho(y)(\xi\otimes\delta_a),\xi\otimes\delta_a\rangle
 =\sum_{J\in\mathfrak P}\langle\sigma(y_{K[J]})d_J\xi,d_J\xi\rangle.
\]
By assumption $d_J\xi\in\mathscr H_{K[J]}^\sigma$, and
$\sum_{J\in\mathfrak P}\|d_J\xi\|^2=\|\xi\|^2$.
Lemma~\ref{l:extend} gives $\xi\otimes\delta_a\in\mathscr H_K^\rho$.
By linearity and closedness,
$\mathscr H_K^\rho=d_{[0,1]}\mathscr H\otimes\ell^2(\mathrm{Aff}_2)$.

We construct almost invariant unit vectors for $\lambda_{\mathrm{Aff}_2}$.
Identify $(j,t)\in\Z\times\Z[1/2]$ with the map $x\mapsto2^j(x+t)$.
The group law is $(k,s)(j,t)=(k+j,t+2^{-j}s)$. For $m\ge1$, put
\[
 T_m=2^{-2m}\{0,\ldots,2^{4m}-1\},\qquad
 E_m=\{-m,\ldots,m\}\times T_m.
\]
Fix $a=(k,s)\in\mathrm{Aff}_2$. For all sufficiently large $m$,
$2^ms\in\Z$. For $|j|\le m$ the translation $2^{-j}s$ is then an
integer multiple of $2^{-2m}$, and
\[
 \frac{|(T_m+2^{-j}s)\setminus T_m|}{|T_m|}
 \le\frac{2^{2m-j}|s|}{2^{4m}}\le 2^{-m}|s|.
\]
At most $|k|$ indices $j\in\{-m,\ldots,m\}$ satisfy $|k+j|>m$.
Thus for
$\eta_m=|E_m|^{-1/2}\mathbf 1_{E_m}$ we have
\[
 \|\lambda_{\mathrm{Aff}_2}(a)\eta_m-\eta_m\|_2^2
 =\frac{2|aE_m\setminus E_m|}{|E_m|}
 \le\frac{2|k|}{2m+1}+2^{1-m}|s|\longrightarrow0.
\]

For $g\in K$, the orthogonality of the projections $d_{gJ}$ gives
\begin{align*}
 &\|\widetilde u_g(\xi\otimes\eta_m)-u_g\xi\otimes\eta_m\|^2\\
 &\quad=\sum_{J\in\mathfrak P}\|d_J\xi\|^2
 \|\lambda_{\mathrm{Aff}_2}(\gamma(g,J))\eta_m-\eta_m\|^2
 \longrightarrow0,
\end{align*}
where $\mathfrak P$ is a source partition for $g$. Also,
$\widetilde v_b(\xi\otimes\eta_m)=v_b\xi\otimes\eta_m$ for all $b\in\mathbb F_r$.
For $x\in\C[K\times\mathbb F_r]$ with $\deg x\le n$, we obtain
\[
 \|\sigma(x)\xi\|=\lim_{m\to\infty}\|\rho(x)(\xi\otimes\eta_m)\|
 \le\alpha^n\|x\|\,\|\xi\|.
\]
Thus $d_{[0,1]}\le p_K$.
\end{proof}

\begin{corollary}\label{c:points}
For every $K\le F$ and every finite set $A\subseteq[0,1]$,
we have $p_{K[A]}=p_K$.
\end{corollary}

\begin{proof}
Define
\[
 r_s=\bigvee_{0\le t\le s}p_{K[t]}\qquad(s\in [0,1]).
\]
For $g\in K$, Lemma~\ref{l:space}(\ref{it:conj}) gives
\[
 u_gr_su_g^*=\bigvee_{0\le t\le s}p_{gK[t]g^{-1}}
 =\bigvee_{0\le t\le s}p_{K[g(t)]}=r_{g(s)}.
\]
Also, $r_0=p_K$ and each $r_s$ commutes with every $v_b$.

Fix a standard dyadic interval $J=[s,t]$. Since $g(s)=s$ for
$g\in K[J]$, we have $r_s\in\sigma(K[J]\times\mathbb F_r)'$.
In particular, $r_s$ commutes with $p_{K[J]}$. For $s<x\le t$,
$K[J]\le K[x]$, so $p_{K[x]}\le p_{K[J]}$ by
Lemma~\ref{l:space}(\ref{it:order}). Consequently,
\[
 r_t=r_s\vee\bigvee_{s<x\le t}p_{K[x]}\le r_s\vee p_{K[J]},
 \qquad r_t-r_s\le (1-r_s)p_{K[J]}\le p_{K[J]}.
\]
Lemma~\ref{l:affine} gives $r_1-r_0\le p_K=r_0$. Since
$(r_1-r_0)r_0=0$, we obtain
\[
 p_K\le p_{K[t]}\le r_1=r_0=p_K\qquad(0\le t\le1).
\]
For $A=\{t_1,\ldots,t_m\}$, put $K_0=K$ and $K_j=K_{j-1}[t_j]$.
Then $p_{K[A]}=p_{K_m}=\cdots=p_{K_0}=p_K$.
\end{proof}

\subsection{The joint spectrum and equivariant selection of points}\label{ss:selection}
Recall that $\mathfrak U$ consists of finite unions of open
intervals with dyadic endpoints in $[0,1]$ and that $F(U)$ consists
of the elements of $F$ supported in $U$. We apply
Corollary~\ref{c:points} to the endpoints of these intervals.

\begin{lemma}\label{l:comm}
The projections $p_{F(U)}$, $U\in\mathfrak U$, commute pairwise.
\end{lemma}

\begin{proof}
Let $U,V\in\mathfrak U$ and let $A$ be the set of endpoints of the
components of $V$. For $H=F(U)[A]$, Corollary~\ref{c:points} gives
$p_H=p_{F(U)}$. Since $hV=V$ for $h\in H$, we have
$u_hp_{F(V)}u_h^*=p_{F(hV)}=p_{F(V)}$.
As $p_{F(V)}$ also commutes with every $v_b$,
\[
 p_{F(V)}\in\sigma(H\times\mathbb F_r)',\qquad
 p_{F(U)}=p_H\in\sigma(H\times\mathbb F_r)''.
\]
Thus $p_{F(V)}$ and $p_{F(U)}$ commute.
\end{proof}

We now assume the hypothesis of Theorem~\ref{t:geom} and may suppose
that $\mathscr H\ne\{0\}$. To prove $p_F=1$, it suffices to consider
the projection for $U=(0,1)$. Indeed, the kernel of the homomorphism
\[
 F\to\Z^2,\qquad
 g\mapsto\bigl(-\log_2 g'(0+),-\log_2 g'(1-)\bigr)
\]
is $F((0,1))$, since $g$ is affine near each endpoint. The quotient
$F/F((0,1))$ is abelian. Applying Lemma~\ref{l:quot} to $F((0,1))$
and the hypothesis of Theorem~\ref{t:geom} to $H=K=F(\varnothing)=\{e\}$ gives
\begin{equation}\label{eq:ends}
 p_{F((0,1))}=p_F,\qquad p_{F(\varnothing)}=1.
\end{equation}

By Lemma~\ref{l:comm}, the projections $(p_{F(U)})_{U\in\mathfrak U}$
have a joint spectral measure $\Pi$ on $\Omega=\{0,1\}^{\mathfrak U}$. The coordinate
$\chi_U$ of $\chi\in\Omega$ satisfies $\Pi\{\chi_U=1\}=p_{F(U)}$.
On a cylinder set, $\Pi$ is the product of the projections
$p_{F(U)}$ for the coordinates fixed at $1$ and $1-p_{F(U)}$ for
the coordinates fixed at $0$. The action of $F$ on $\Omega$ is given
by $(g\chi)_U=\chi_{g^{-1}U}$. Since $gF(U)g^{-1}=F(gU)$,
Lemma~\ref{l:space}(\ref{it:conj}) and $p_{F(U)}v_b=v_bp_{F(U)}$ give
\begin{equation}\label{eq:cov}
 u_g\Pi(S)u_g^*=\Pi(gS),\qquad \Pi(S)v_b=v_b\Pi(S)
\end{equation}
for $g\in F$, $b\in\mathbb F_r$ and every Borel set $S\subseteq\Omega$.
The identities in \eqref{eq:cov} extend from cylinders to all Borel sets
by countable additivity.

Choose a dense sequence $(\xi_j)_{j\ge1}$ in the unit sphere of $\mathscr H$
and define a probability measure $\nu$ on $\Omega$ by
\[
 \nu(S)=\sum_{j\ge1}2^{-j}\langle \Pi(S)\xi_j,\xi_j\rangle.
\]
Then $\nu(S)=0$ if and only if $\Pi(S)=0$. By \eqref{eq:cov}, $F$ preserves
the class of $\nu$-null sets. We do not assume that $\nu$ is $F$-invariant.

For $\chi\in\Omega$, let $\mathfrak B_\chi=\{U\in\mathfrak U:\chi_U=0\}$.
If $U,V\in\mathfrak U$ are disjoint, then $F(U)$ and $F(V)$ commute elementwise.
By the hypothesis of Theorem~\ref{t:geom},
\[
 \Pi\{\chi_U=\chi_V=0\}=(1-p_{F(U)})(1-p_{F(V)})=0.
\]
Thus the Borel set
\[
 \Omega_0=\Omega\setminus
 \bigcup_{\substack{U,V\in\mathfrak U\\U\cap V=\varnothing}}
 \{\chi:\chi_U=\chi_V=0\}
\]
is conull by countability of $\mathfrak U$. For $\chi\in\Omega_0$,
the members of $\mathfrak B_\chi$ are nonempty and intersect pairwise.
Since $\mathfrak B_{g\chi}=g\mathfrak B_\chi$, $\Omega_0$ is $F$-invariant.

Pairwise intersection alone does not guarantee a common point for
a family of finite unions of intervals. We use the order on $[0,1]$
to select a sequence of points meeting the closure of every member
of $\mathfrak B_\chi$. Each selection is $F$-equivariant.

\begin{lemma}\label{l:points}
There are Borel maps $z_j:\Omega\to[0,1]$, $j\ge1$, such that for every
$\chi\in\Omega_0$,
\begin{align}
 z_j(g\chi)&=g(z_j(\chi))\qquad(g\in F,\ j\ge1),\label{eq:marks}\\
 U\in\mathfrak B_\chi&\ \Longrightarrow\
 \overline U\cap\{z_j(\chi):j\ge1\}\ne\varnothing.\label{eq:hit}
\end{align}
\end{lemma}

\begin{proof}
Fix $\chi\in\Omega_0$. For $m\ge1$, set
\[
 \mathfrak C_m(\chi)=\{\overline U:U\in\mathfrak B_\chi,\
 U\text{ has at most }m\text{ connected components}\}.
\]
We first find a finite transversal, a finite set meeting every
$C\in\mathfrak C_m(\chi)$. Assume $\mathfrak C_m(\chi)\ne\varnothing$.
If for some $\delta>0$ every $C\in\mathfrak C_m(\chi)$ contains an
interval of length at least $\delta$, the endpoints of any finite
partition of $[0,1]$ of mesh less than $\delta$ form a transversal.
Otherwise choose $C_n\in\mathfrak C_m(\chi)$ such that the maximum
length $\delta_n$ of the components of $C_n$ tends to zero.
Choose $x_{n,1},\ldots,x_{n,m}\in C_n$ meeting every component, allowing
repetitions. Passing to a subsequence, we may assume that
$x_{n,i}\to x_i$ for $1\le i\le m$. For every $C\in\mathfrak C_m(\chi)$,
we have $C\cap C_n\ne\varnothing$, so
\[
 \min_{1\le i\le m}\operatorname{dist}(x_{n,i},C)\le\delta_n.
\]
Since $C$ is closed, $x_i\in C$ for some $i$. Hence $\{x_1,\ldots,x_m\}$
is a transversal of $\mathfrak C_m(\chi)$.

We now select a transversal equivariantly. Start with
$\mathfrak C=\mathfrak C_m(\chi)$. For $j\ge1$ let
$\Delta_j=\{(t_1,\ldots,t_j)\in[0,1]^j:t_1\le\cdots\le t_j\}$ and put
\[
 T_j(\mathfrak C)=
 \{t\in\Delta_j:\{t_1,\ldots,t_j\}\cap C\ne\varnothing
     \text{ for all } C\in\mathfrak C\}.
\]
Each $T_j(\mathfrak C)$ is compact. If $\mathfrak C\ne\varnothing$, set
\[
 k=\min\{j\ge1:T_j(\mathfrak C)\ne\varnothing\},\qquad
 a=\min\{t_1:(t_1,\ldots,t_k)\in T_k(\mathfrak C)\}.
\]
Record $a$ and replace $\mathfrak C$ by
$\mathfrak C'=\{C\in\mathfrak C:a\notin C\}$. The last $k-1$
coordinates of a minimizing tuple meet every member of $\mathfrak C'$.
Conversely, adjoining $a$ to a transversal of $\mathfrak C'$ gives a
transversal of $\mathfrak C$. Thus the minimum transversal size drops
by one at each step. Once $\mathfrak C=\varnothing$, record $0$ at
every subsequent step. Each $g\in F$ preserves the number of components
and the order on $[0,1]$, so
\[
 \mathfrak C_m(g\chi)=g\mathfrak C_m(\chi),\qquad
 T_j(g\mathfrak C)=g^{\times j}T_j(\mathfrak C).
\]
Thus the point selected for $g\mathfrak C$ is $g(a)$. Equivariance
persists for the empty family since $g(0)=0$.

To verify measurability, enumerate the possible closures $\overline U$ as
$(C_i)_{i\ge1}$ and put $\mathfrak C^{(n)}=\mathfrak C\cap\{C_1,\ldots,C_n\}$.
For $s\in\mathbb Q\cap[0,1]$, compactness gives
\[
 T_j(\mathfrak C)\cap\{t_1\le s\}\ne\varnothing
 \iff T_j(\mathfrak C^{(n)})\cap\{t_1\le s\}\ne\varnothing
 \text{ for every }n.
\]
For fixed $n$, the condition on the right depends only on membership
of $C_1,\ldots,C_n$ in $\mathfrak C$. Initially each event
$C_i\in\mathfrak C_m(\chi)$ is Borel by countability of $\mathfrak U$.
Emptiness of $\mathfrak C$ is also a Borel condition. For
$\mathfrak C\ne\varnothing$, taking $s=1$ determines $k$, and varying
$s$ determines $a$. The Borel property passes to the next step since
$C_i\in\mathfrak C'$ precisely when $C_i\in\mathfrak C$ and $a\notin C_i$.

Fix an enumeration of all pairs of positive integers. For the $j$-th
pair $(m,n)$, let $z_j(\chi)$ be the point recorded at step $n$ for
$\mathfrak C_m(\chi)$. Set $z_j=0$ on $\Omega\setminus\Omega_0$.
The maps $z_j$ satisfy \eqref{eq:marks} and \eqref{eq:hit}.
\end{proof}

\subsection{Removing finitely many selected points}
The point supplied by Lemma~\ref{l:points} for $U\in\mathfrak B_\chi$
may lie on the boundary of $U$. In Section~\ref{ss:subdivisions}
we need a point in $U$ even after discarding finitely many selected
points. We prove that for almost every $\chi$, each
$U\in\mathfrak B_\chi$ contains infinitely many distinct selected points.

It suffices to find, for each $\ell$, a set $V$ with $\chi_V=0$
whose closure lies in $U$ and avoids the first $\ell$ selected
points. We can then apply \eqref{eq:hit} to $V$.

For $\ell\ge0$, write $Z_\ell(\chi)=\{z_j(\chi):1\le j\le \ell\}$, with
$Z_0(\chi)=\varnothing$. For $U\in\mathfrak U$, let
\[
 A_\ell(U)=\{\chi\in\Omega:\chi_V=1\text{ for all }V\in\mathfrak U
              \text{ with }\overline V\subseteq U\setminus Z_\ell(\chi)\}
\]
and $p_\ell(U)=\Pi(A_\ell(U))$. The sets $A_\ell(U)$ are Borel by
Lemma~\ref{l:points} and the countability of $\mathfrak U$.

\begin{lemma}\label{l:finite}
For every $U\in\mathfrak U$ and $\ell\ge0$, $p_\ell(U)\le p_{F(U)}$.
\end{lemma}

\begin{proof}
Choose $V_i\in\mathfrak U$ increasing to $U$ with $\overline{V_i}\subseteq U$.
Since $\supp g$ is compact for every $g\in F(U)$, we have
$F(U)=\bigcup_i F(V_i)$. By Lemma~\ref{l:space}(\ref{it:union}),
\[
 p_0(U)\le\bigwedge_i p_{F(V_i)}=p_{F(U)}.
\]

Let $\ell\ge1$ and assume $p_{\ell-1}(V)\le p_{F(V)}$ for every
$V\in\mathfrak U$. Fix $U\in\mathfrak U$, write $K=F(U)$ and define
\[
 r_t=p_\ell(U)\Pi\{\chi:z_\ell(\chi)\le t\}\qquad(t\in [0,1]).
\]
For $g\in K$, we have $gU=U$ and $g\mathfrak U=\mathfrak U$. By \eqref{eq:marks},
$gA_\ell(U)=A_\ell(U)$ modulo null sets. Hence \eqref{eq:cov} gives
$u_gr_tu_g^*=r_{g(t)}$ and $r_tv_b=v_br_t$ for all $b\in\mathbb F_r$.
The projections $r_t$ are increasing. Since $0\notin U$,
\[
 A_\ell(U)\cap\{z_\ell=0\}\subseteq A_{\ell-1}(U),\qquad
 r_0\le p_{\ell-1}(U)\le p_{F(U)}.
\]

Let $J=[s,t]$ be a standard dyadic interval and set $U'=U\setminus J$.
If $s<z_\ell(\chi)\le t$, then
$U'\setminus Z_{\ell-1}(\chi)\subseteq U\setminus Z_\ell(\chi)$.
Hence $A_\ell(U)\cap\{s<z_\ell\le t\}\subseteq A_{\ell-1}(U')$.
By induction,
\[
 r_t-r_s=\Pi\bigl(A_\ell(U)\cap\{s<z_\ell\le t\}\bigr)
 \le p_{\ell-1}(U')\le p_{F(U')}.
\]

Put $H=K[J]$ and extend each $h\in H$ by the identity outside $[0,1]$.
Since $h$ fixes both endpoints of $J$, the chain rule gives a homomorphism
\[
 \psi_J:H\to\Z^2,\qquad
 \psi_J(h)=\bigl(\log_2 h'(s-),\log_2 h'(t+)\bigr).
\]
Each $h\in H$ fixes $J$ pointwise. By piecewise linearity,
\[
 h\in\ker\psi_J
 \iff h\text{ fixes a neighborhood of }J\text{ pointwise}
 \iff h\in F(U').
\]
Thus $H/F(U')\cong\psi_J(H)\le\Z^2$. Lemma~\ref{l:quot} gives
$r_t-r_s\le p_{F(U')}=p_{K[J]}$. By Lemma~\ref{l:affine},
$r_1-r_0\le p_K$. Since $r_0\le p_K$ as well,
$p_\ell(U)=r_0\vee(r_1-r_0)\le p_K$.
\end{proof}

The sets $A_\ell(U)$ increase with $\ell$. By Lemma~\ref{l:finite},
\begin{equation}\label{eq:finite}
 \Pi\Bigl(\bigcup_{\ell\ge0}A_\ell(U)\Bigr)\le p_{F(U)}.
\end{equation}
Write $Z(\chi)=\{z_j(\chi):j\ge1\}$. We claim that on an $F$-invariant
conull Borel subset of $\Omega_0$, for all $U\in\mathfrak U$,
\begin{equation}\label{eq:infhit}
 \chi_U=0\quad\Longrightarrow\quad U\cap Z(\chi)\text{ is infinite}.
\end{equation}
For $\chi\in\Omega_0$ we have
\[
 U\cap Z(\chi)\subseteq Z_\ell(\chi)\quad\Longrightarrow\quad
 \chi\in A_\ell(U).
\]
Indeed, if $U\cap Z(\chi)\subseteq Z_\ell(\chi)$ and
$\overline V\subseteq U\setminus Z_\ell(\chi)$, then
$\overline V\cap Z(\chi)=\varnothing$, so $\chi_V=1$ by \eqref{eq:hit}.
Every finite subset of $Z(\chi)$ lies in some $Z_\ell(\chi)$.
On the other hand, \eqref{eq:finite} gives
\[
 \Pi\Bigl(\{\chi_U=0\}\cap\bigcup_{\ell\ge0}A_\ell(U)\Bigr)
 =(1-p_{F(U)})\Pi\Bigl(\bigcup_{\ell\ge0}A_\ell(U)\Bigr)=0.
\]
Remove from $\Omega_0$ all $F$-translates of
$\{\chi_U=0\}\cap\bigcup_{\ell\ge0}A_\ell(U)$ for every $U\in\mathfrak U$.
The remaining set satisfies \eqref{eq:infhit} and is conull by countability
and \eqref{eq:cov}.

\section{The proofs of Theorems B and A}\label{s:geometry}

It remains to prove $p_F=1$ in Theorem~\ref{t:geom}. Fixing
finitely many of the points selected in Section~\ref{s:points}
gives no new estimate. By Corollary~\ref{c:points}, the projection
for their pointwise stabilizer is $p_F$ itself.

We use the first $n$ points to subdivide $[0,1]$ and retain the
dyadic intervals containing infinitely many distinct selected
points in their interiors. The retained intervals miss only finitely
many selected points. By \eqref{eq:infhit}, the estimate \eqref{eq:test}
holds for the pointwise stabilizer of these intervals on the
corresponding spectral subspace (Lemma~\ref{l:piece}). Eventual
equivariance of the tuples of interval parametrizations
(Lemma~\ref{l:eventual}) allows us to pass from the stabilizers to $F$.

\subsection{Eventually equivariant dyadic subdivisions}\label{ss:subdivisions}
Fix $n\ge1$ and $\chi\in\Omega$. Recall that
$Z_n(\chi)=\{z_1(\chi),\ldots,z_n(\chi)\}$ and
$Z(\chi)=\bigcup_{n\ge1} Z_n(\chi)$. Starting with $[0,1]$, bisect each
standard dyadic interval $J$ for which $J^\circ$ contains at least
two distinct points of $Z_n(\chi)$. Here interiors are taken in
$\mathbb R$. The subdivision terminates since sufficiently short
intervals contain at most one point of the finite set $Z_n(\chi)$.

Retain a leaf $J$ if $J^\circ\cap Z(\chi)$ is infinite.
For each standard dyadic interval $J$, let $\iota_J:[0,1]\to J$ be
the increasing affine bijection. For a tuple $a=(a_1,\ldots,a_k)$ of
maps $[0,1]\to[0,1]$ and $g\in F$, set $ga=(g\circ a_1,\ldots,g\circ a_k)$.
Let $\mathfrak L$ be the union of the $F$-orbits of finite tuples of
maps $\iota_J$, including the empty tuple. We equip the countable set
$\mathfrak L$ with the discrete topology. A tuple in $\mathfrak L$ may
contain nonaffine maps.

Define $a_n:\Omega\to\mathfrak L$ by taking $a_n(\chi)$ to be the tuple
of maps $\iota_J$ for the retained leaves in left-to-right order.
The bisection and retention conditions are Borel since the $z_j$ are Borel and
\[
 \{\chi:|J^\circ\cap Z(\chi)|=\infty\}
 =\bigcap_{k\ge1}\bigcup_{m\ge1}
   \{\chi:|J^\circ\cap Z_m(\chi)|\ge k\}.
\]
There are only countably many finite dyadic trees, so $a_n$ is Borel.

For a tuple $a$ of leaf parametrizations $\iota_J$, let $I(a)$ be the
union of the corresponding closed leaves. Then
\begin{equation}\label{eq:miss}
 Z(\chi)\setminus I(a_n(\chi))\text{ is finite}.
\end{equation}
Indeed, $J^\circ\cap Z(\chi)$ is finite for every discarded leaf $J$,
and the partition has only finitely many endpoints.

\begin{lemma}\label{l:eventual}
For $g\in F$ and $\chi\in\Omega$ satisfying \eqref{eq:marks}, we have
\[
 a_n(g\chi)=g a_n(\chi)\qquad\text{for all sufficiently large }n.
\]
\end{lemma}

\begin{proof}
Fix a source partition $\mathfrak P$ for $g$ and put
\[
 \mathfrak P_\infty=\{I\in\mathfrak P:|I^\circ\cap Z(\chi)|=\infty\}.
\]
By \eqref{eq:marks}, $Z_n(g\chi)=gZ_n(\chi)$ and $Z(g\chi)=gZ(\chi)$.
Since $\mathfrak P$ is finite, for all sufficiently large $n$,
\[
 |(gI)^\circ\cap Z_n(g\chi)|=|I^\circ\cap Z_n(\chi)|\ge2
 \qquad(I\in\mathfrak P_\infty).
\]
For each $I\in\mathfrak P_\infty$, the subdivision for $\chi$ bisects
$I$ and all dyadic ancestors of $I$. The subdivision for $g\chi$ bisects
$gI$ and all dyadic ancestors of $gI$.

For any retained leaf $J$ of the subdivision for $\chi$, some
$I\in\mathfrak P$ satisfies $|J^\circ\cap I^\circ\cap Z(\chi)|=\infty$
since $\mathfrak P$ has only finitely many endpoints. Thus
$I\in\mathfrak P_\infty$. The dyadic intervals $I,J$ are nested, and
$J\subsetneq I$ since $I$ and all ancestors of $I$ are bisected.
Likewise, every retained leaf for $g\chi$ is properly contained in
some $gI$ with $I\in\mathfrak P_\infty$.

On each $I\in\mathfrak P_\infty$, the affine map $g|_I$ respects
bisections. For every standard dyadic interval $J\subseteq I$,
\[
 g(J^\circ\cap Z_m(\chi))=(gJ)^\circ\cap Z_m(g\chi)
 \qquad(m\ge1).
\]
Taking $m=n$ gives the same bisection rule on $J$ and $gJ$.
Induction on the depth below $I$ therefore matches the leaves in
$I$ with those in $gI$. Taking the union over $m$ shows that
corresponding leaves are retained together. If $\mathfrak P_\infty$
is empty, both tuples are empty. Otherwise $g$ preserves their order
and $g\circ\iota_J=\iota_{gJ}$ for each retained leaf $J$.
In either case $a_n(g\chi)=g a_n(\chi)$.
\end{proof}

Recall that $\Pi$ is the joint spectral measure on
$\Omega=\{0,1\}^{\mathfrak U}$ with $\Pi\{\chi_U=1\}=p_{F(U)}$.
For $a\in\mathfrak L$, let
\[
 p_{n,a}=\Pi\{\chi:a_n(\chi)=a\},\qquad H_a=\{g\in F:ga=a\}.
\]

\begin{lemma}\label{l:piece}
For every $n\ge1$ and $a\in\mathfrak L$, $p_{n,a}\le p_{H_a}$.
\end{lemma}

\begin{proof}
If $a$ is outside the range of $a_n$, then $p_{n,a}=0$. Otherwise,
for each entry $\iota_J$ of $a$, $g\circ\iota_J=\iota_J$
if and only if $g$ fixes $J$ pointwise. Hence $H_a=F[I(a)]$.
Write $U_a=(0,1)\setminus I(a)=\bigsqcup_{j=1}^m(s_j,t_j)$.
Since $H_a$ fixes each $s_j$ and $t_j$, the map
\[
 H_a\longrightarrow\Z^{2m},\qquad
 g\longmapsto\bigl(\log_2 g'(s_j+),\log_2 g'(t_j-)\bigr)_{j=1}^m
\]
is a homomorphism with kernel $F(U_a)$, as in Lemma~\ref{l:finite}.
Thus $p_{H_a}=p_{F(U_a)}$ by Lemma~\ref{l:quot}. For the empty tuple,
the equality reduces to \eqref{eq:ends}.

By \eqref{eq:miss} and \eqref{eq:infhit}, modulo null sets,
\[
 \{a_n=a\}\subseteq\{\chi:|U_a\cap Z(\chi)|<\infty\}
 \subseteq\{\chi:\chi_{U_a}=1\}.
\]
Applying $\Pi$ gives $p_{n,a}\le p_{F(U_a)}=p_{H_a}$.
\end{proof}

\begin{proof}[Proof of Theorem~\ref{t:geom}]
Recall that $\sigma(g,h)=u_gv_h$ acts on $\mathscr H$ and that
$(1-p_H)(1-p_K)=0$ whenever $H,K\le F$ commute elementwise.
To prove $p_F=1$, we must show that every $\xi\in\mathscr H$ satisfies
\eqref{eq:test} with $K=F$. We first prove the bound for an auxiliary representation.

Let $\rho(g)\delta_a=\delta_{ga}$ on $\ell^2(\mathfrak L)$ and put
$\widetilde\sigma(g,h)=\sigma(g,h)\otimes\rho(g)$.
Define $j_n:\mathscr H\to\mathscr H\otimes\ell^2(\mathfrak L)$ by
\[
 j_n\xi=\sum_{a\in\mathfrak L}p_{n,a}\xi\otimes\delta_a.
\]
The projections $p_{n,a}$ are pairwise orthogonal and sum to $1$,
so $j_n$ is an isometry. For $\eta_a=p_{n,a}\xi$, we have
\[
 \langle\widetilde\sigma(g,h)(\eta_a\otimes\delta_a),\eta_a\otimes\delta_a\rangle
 =\mathbf 1_{H_a}(g)\langle\sigma(g,h)\eta_a,\eta_a\rangle.
\]
By Lemma~\ref{l:piece}, $\eta_a\in\mathscr H_{H_a}^\sigma$.
Lemma~\ref{l:extend} gives $\eta_a\otimes\delta_a\in\mathscr H_F^{\widetilde\sigma}$.
Since $\mathscr H_F^{\widetilde\sigma}$ is a closed linear subspace by Lemma~\ref{l:space},
\begin{equation}\label{eq:inside}
 j_n\mathscr H\subseteq\mathscr H_F^{\widetilde\sigma}.
\end{equation}
The inclusion only requires $p_{n,a}\le p_{H_a}$.
We do not need $p_{n,a}$ to commute with $u_g$ for $g\in H_a$.

We now show that $j_n$ asymptotically intertwines $\sigma$ and
$\widetilde\sigma$. Since $v_h$ commutes with every spectral projection
of $\Pi$ by \eqref{eq:cov}, we have $j_nv_h=(v_h\otimes1)j_n$.
Fix $g\in F$ and $\xi\in\mathscr H$ and set
$\nu_\xi(S)=\langle \Pi(S)\xi,\xi\rangle$. By the covariance
$u_g\Pi(S)u_g^*=\Pi(gS)$, the
$a$-coordinates of $(u_g^*\otimes1)j_nu_g\xi$ and
$(1\otimes\rho(g))j_n\xi$ are
\[
 \Pi\{\chi:a_n(g\chi)=a\}\xi\qquad\text{and}\qquad
 \Pi\{\chi:g a_n(\chi)=a\}\xi,
\]
respectively. If $a_n(g\chi)\ne g a_n(\chi)$, the two indicator
functions differ for exactly two values of $a$. Thus
\begin{align*}
 &\|j_nu_g\xi-(u_g\otimes\rho(g))j_n\xi\|^2\\
 &\quad=\int_\Omega\sum_{a\in\mathfrak L}
 |\mathbf 1_{\{a_n(g\chi)=a\}}-\mathbf 1_{\{g a_n(\chi)=a\}}|^2\,d\nu_\xi(\chi)\\
 &\quad=2\nu_\xi\{\chi:a_n(g\chi)\ne g a_n(\chi)\}
 \longrightarrow0
\end{align*}
by Lemma~\ref{l:eventual} and bounded convergence, since $\nu_\xi$ is
finite and absolutely continuous with respect to $\nu$. Indeed, every
$\nu$-null set has zero spectral projection.
For $x\in\C[F\times\mathbb F_r]$ with $\deg x\le s$, linearity gives
$\|j_n\sigma(x)\xi-\widetilde\sigma(x)j_n\xi\|\to0$. By \eqref{eq:inside},
\[
 \|\sigma(x)\xi\|=\lim_{n\to\infty}\|\widetilde\sigma(x)j_n\xi\|
 \le\alpha^s\|x\|\,\|\xi\|.
\]
Hence $p_F=1$.
\end{proof}

\begin{proof}[Proof of Theorem~\ref{t:B}]
Let $d\ge1$, let $p$ be a nonzero projection in
$\mathcal N=M_d(\mathcal L(F))$ with trace $\tau=\tr_d\otimes\tau_F$,
and let $\varphi:\mathbb F_r\to\mathrm U(p\mathcal N p)$ be a group
homomorphism.
Recall that $q=2r-1$ and that $\mathbf t_N(\varphi)$ has
$(k,h)$-entry $\varphi(h^{-1}k)$ for $k,h\in B_N$.
If $\liminf_{N\to\infty}\|\mathbf t_N(\varphi)\|^{1/N}<q$, we can
choose $1<\beta<\alpha^2<q$ and $N_i\to\infty$ with
$\|\mathbf t_{N_i}(\varphi)\|\le\beta^{N_i}$. For $G=F$, the
representation of Section~\ref{ss:trace} on $L^2(\mathcal N,\tau)p$ is
\[
 \sigma(g,b)\xi=(1_d\otimes\lambda_F(g))\xi\varphi(b)^*
 \qquad(g\in F,\ b\in\mathbb F_r).
\]
By Proposition~\ref{p:local}, $(1-p_H)(1-p_K)=0$ whenever $H,K\le F$
commute elementwise. Thus Theorem~\ref{t:geom} gives $p_F=1$, whereas
Proposition~\ref{p:global} gives $p_F=0$ on the nonzero space
$L^2(\mathcal N,\tau)p$. Thus the lower limit is at least $q$, and
\eqref{eq:elementary} yields
\[
 q\le\liminf_{N\to\infty}\|\mathbf t_N(\varphi)\|^{1/N}
 \le\limsup_{N\to\infty}\|\mathbf t_N(\varphi)\|^{1/N}
 \le\lim_{N\to\infty}|B_N|^{1/N}=q.\qedhere
\]
\end{proof}

\begin{proof}[Proof of Theorem~\ref{t:A}]
Suppose that for some $d\ge1$ there is a nonzero $*$-homomorphism
$\theta:\Cr(\mathbb F_2)\to M_d(\mathcal L(F))$. Let $p=\theta(1)$. Then
\[
 \varphi:\mathbb F_2\to\mathrm U(pM_d(\mathcal L(F))p),\qquad
 \varphi(h)=\theta(\lambda_{\mathbb F_2}(h))
\]
is a group homomorphism. By complete contractivity of $\theta$, the
amplification $\theta_{B_N}=\id_{M_{B_N}(\C)}\otimes\theta$ satisfies
\[
 \|\mathbf t_N(\varphi)\|
 =\|\theta_{B_N}(\mathbf t_N(\lambda_{\mathbb F_2}))\|
 \le\|\mathbf t_N(\lambda_{\mathbb F_2})\|.
\]
Taking $N$-th roots and passing to the limit gives $3\le\sqrt3$
by Theorem~\ref{t:B} and Proposition~\ref{p:regular}, a contradiction.
A unital normal embedding of $\mathcal L(\mathbb F_2)$ into a nonzero
corner of $M_d(\mathcal L(F))$ would restrict to a nonzero
$*$-homomorphism on $\Cr(\mathbb F_2)$.
\end{proof}

In fact, the two assertions of Theorem~\ref{t:A} are equivalent.
With $\theta$ and $p$ as in the proof, the normalized trace on
$pM_d(\mathcal L(F))p$ would induce the canonical trace on
$\Cr(\mathbb F_2)$ by Powers' theorem~\cite{Pow}. The tracial GNS
construction would then extend $\theta$ to a unital normal embedding
of $\mathcal L(\mathbb F_2)$ into $pM_d(\mathcal L(F))p$.

\subsection{Embeddings with a conditional expectation}\label{ss:amplifications}
Every infinite amplification of $\mathcal L(F)$ contains a copy of
$\mathcal L(\mathbb F_2)$ in the first tensor factor.
Corollary~\ref{c:expectation}(1) shows that no corner of such an
amplification admits a conditional expectation onto a copy of
$\mathcal L(\mathbb F_2)$. Composing such an expectation with the
trace on the copy would give a state on the corner invariant under
conjugation by the unitaries of the copy. Proposition~\ref{p:invariant}
shows that this invariance suffices for the conclusion of
Theorem~\ref{t:B}.

For a Hilbert space $\mathscr K$, consider the amplification of
$\mathcal L(F)$ and the faithful normal semifinite trace given by
\[
 \mathcal D=\mathcal B(\mathscr K)\vtensor\mathcal L(F),\qquad
 \operatorname{Tr}=\operatorname{Tr}_{\mathscr K}\otimes\tau_F,
\]
where $\operatorname{Tr}_{\mathscr K}$ is the usual trace. We write
$\|x\|_{j,\operatorname{Tr}}=\operatorname{Tr}(|x|^j)^{1/j}$ for the
norm on $L^j(\mathcal D,\operatorname{Tr})$, $j=1,2$. For a projection $p$
in $\mathcal D$ and a unitary $u\in p\mathcal Dp$, write
$\operatorname{Ad}u(x)=uxu^*$ for $x\in p\mathcal Dp$.

\begin{proposition}\label{p:invariant}
Let $2\le r<\infty$, $q=2r-1$ and let $p\in\mathcal D$ be a nonzero
projection. Suppose that $\varphi:\mathbb F_r\to\mathrm U(p\mathcal Dp)$
is a group homomorphism and that $p\mathcal Dp$ admits a state invariant under
$\operatorname{Ad}\varphi(b)$ for all $b\in\mathbb F_r$. Then
\[
 \lim_{N\to\infty}\|\mathbf t_N(\varphi)\|^{1/N}=q.
\]
\end{proposition}

\begin{proof}
Suppose that $\liminf_{N\to\infty}\|\mathbf t_N(\varphi)\|^{1/N}<q$.
As in the proof of Theorem~\ref{t:B}, choose $1<\beta<\alpha^2<q$ and
$N_i\to\infty$ with $\|\mathbf t_{N_i}(\varphi)\|\le\beta^{N_i}$.

Let $f=f_0\otimes1$, where $f_0$ is a nonzero
finite-rank projection on $\mathscr K$. Since $\mathcal L(F)$ is McDuff,
there is a normal isomorphism $\iota_f:\mathcal L(F)\to f\mathcal D f$.
On $\mathscr H_f=fL^2(\mathcal D,\operatorname{Tr})p$ consider
\[
 \sigma_f(g,b)\xi=\iota_f(\lambda_F(g))\xi\varphi(b)^*
 \qquad(g\in F,\ b\in\mathbb F_r).
\]
We claim that $p_F^{\sigma_f}=1$, that is, every vector in $\mathscr H_f$
satisfies \eqref{eq:test} for $\sigma_f$ with $K=F$.
We first verify the estimate of Lemma~\ref{l:cross} for $\sigma_f$.
Let $H,K\le F$ commute elementwise. For $x\in\C[H\times\mathbb F_r]$
and $y\in\C[K\times\mathbb F_r]$ of degree at most $N$ and norm at
most one, we need to show that
\[
 \|\sigma_f(y)^*\sigma_f(x)\|\le\|\mathbf t_N(\varphi)\|.
\]
As in Lemma~\ref{l:cross}, put
$x_h=\iota_f(x(\,\cdot\,,h))$ and $y_k=\iota_f(y(\,\cdot\,,k))$.
For $\xi,\eta\in\mathscr H_f$, using $y_k^*x_h=x_hy_k^*$ and
cyclicity of the trace, we obtain
\[
 \langle\sigma_f(x)\xi,\sigma_f(y)\eta\rangle
 =\sum_{h,k\in B_N}\langle\varphi(h)^*\varphi(k)\eta^*x_h,\xi^*y_k\rangle,
\]
since products of two $L^2$ elements belong to $L^1$. Here
$\eta^*x_h$ and $\xi^*y_k$ belong to $pL^2(\mathcal D,\operatorname{Tr})f$.
The row bounds $\sum_h x_hx_h^*\le f$ and $\sum_k y_ky_k^*\le f$ yield
\[
 \sum_h\|\eta^*x_h\|_{2,\operatorname{Tr}}^2
 =\operatorname{Tr}\Bigl(\eta\eta^*\sum_h x_hx_h^*\Bigr)
 \le\|\eta\|_{2,\operatorname{Tr}}^2
\]
and similarly $\sum_k\|\xi^*y_k\|_{2,\operatorname{Tr}}^2
\le\|\xi\|_{2,\operatorname{Tr}}^2$. Applying Cauchy--Schwarz to the
matrix $\mathbf t_N(\varphi)$ proves the estimate.

By normality of $\iota_f$, the left action of $F$ is a restriction
of a multiple of $\lambda_F$. Each cyclic subspace of $\sigma_f$ is
separable since $F\times\mathbb F_r$ is countable. The bound
\eqref{eq:cross} holds on each cyclic subspace, so the proof of
Proposition~\ref{p:local} followed by Theorem~\ref{t:geom}
gives $p_F^{\sigma_f}=1$.

Let $\xi\in L^2(\mathcal D,\operatorname{Tr})p$ and let
$(x_b)_{b\in\partial B_n}$ be contractions in $f\mathcal D f$.
Applying \eqref{eq:test} to $f\xi$ and using Theorem~\ref{t:haagerup}
as in the proof of Proposition~\ref{p:global}, we obtain
\[
 \left\|\sum_{b\in \partial B_n}x_b f\xi\varphi(b)^*\right\|_{2,\operatorname{Tr}}
 \le\alpha^n(n+1)\sqrt{|\partial B_n|}\,\|f\xi\|_{2,\operatorname{Tr}}.
\]
Here we use Kaplansky's density theorem for $\iota_f(\C[F])$ as in
\eqref{eq:kap}. Take $x_b=f\varphi(b)f$ and
$\xi\in L^2(p\mathcal Dp,\operatorname{Tr})$.
As $f_0$ increases to $1$ through the finite-rank projections,
\[
 f\varphi(b)f\xi\varphi(b)^*\longrightarrow\varphi(b)\xi\varphi(b)^*
 \quad\text{in }L^2
\]
by strong convergence of left multiplication by $f$ to the identity.
Since $\alpha<\sqrt q$, on $L^2(p\mathcal Dp,\operatorname{Tr})$ we obtain
\[
 \left\|\frac{1}{|\partial B_n|}\sum_{b\in\partial B_n}
 \operatorname{Ad}\varphi(b)\right\|
 \le\frac{\alpha^n(n+1)}{\sqrt{|\partial B_n|}}
 \longrightarrow0.
\]

We show that every spherical average of the conjugations has norm one.
Fix $n$ and put $\mathcal A=p\mathcal Dp$. We identify the predual
$\mathcal A_*$ with $L^1(\mathcal A,\operatorname{Tr})$ via
$h\mapsto\operatorname{Tr}(h\,\cdot\,)$. As in \cite[proof of Theorem~2.2]{LN},
choose a net $(\omega_i)$ of normal states on $\mathcal A$ converging
weak$^*$ to the invariant state. By invariance,
\[
 \bigl(\omega_i\circ\operatorname{Ad}(\varphi(b)^*)-\omega_i\bigr)_{b\in\partial B_n}
 \longrightarrow 0
 \quad\text{weakly in }(\mathcal A_*)^{\partial B_n}.
\]
The tuples obtained from all normal states form a convex set
with zero in the norm closure. Given $\varepsilon>0$, choose a
normal state $\omega=\operatorname{Tr}(h\,\cdot\,)$ with
$h\in L^1(\mathcal A,\operatorname{Tr})_+$ and $\operatorname{Tr}(h)=1$
such that for every $b\in\partial B_n$,
\[
 \|\varphi(b)h\varphi(b)^*-h\|_{1,\operatorname{Tr}}
 =\|\omega\circ\operatorname{Ad}(\varphi(b)^*)-\omega\|<\varepsilon^2.
\]
For the unit vector $\xi=h^{1/2}$, the Powers--St{\o}rmer inequality gives
\[
 \|\varphi(b)\xi\varphi(b)^*-\xi\|_{2,\operatorname{Tr}}^2
 \le\|\varphi(b)h\varphi(b)^*-h\|_{1,\operatorname{Tr}}<\varepsilon^2.
\]
Consequently,
\[
 \left\|\frac{1}{|\partial B_n|}\sum_{b\in\partial B_n}
 \varphi(b)\xi\varphi(b)^*\right\|_{2,\operatorname{Tr}}
 \ge\|\xi\|_{2,\operatorname{Tr}}-\varepsilon=1-\varepsilon.
\]
Letting $\varepsilon\to0$ contradicts the decay of the spherical averages.
The upper limit is at most $q$ by \eqref{eq:elementary}.
\end{proof}

An embedding with expectation means a normal unital embedding whose
range admits a conditional expectation from the ambient algebra.
We do not require the expectation to be normal.

\begin{samepage}
\begin{corollary}\label{c:expectation}
\leavevmode
\begin{enumerate}
\item For every nonzero projection $p\in\mathcal D$, there is no
embedding of $\mathcal L(\mathbb F_2)$ into $p\mathcal Dp$ with
expectation.
\item Let $\mathcal Q$ be a finite von Neumann algebra. If there is
a nonzero $*$-homomorphism
\[
 \Cr(\mathbb F_2)\longrightarrow\mathcal Q\vtensor\mathcal L(F),
\]
then $\mathcal Q$ admits no embedding with expectation into any corner
of any amplification of $\mathcal L(F)$. In particular, $\mathcal Q$
is nonamenable and does not embed normally into $\mathcal L(F)$.
\end{enumerate}
\end{corollary}
\end{samepage}

\begin{proof}
Let $f\in\mathcal D$ be a nonzero projection and
$\mathcal A\subseteq f\mathcal D f$ a finite
von Neumann algebra with unit $f$ and a conditional expectation
$\Phi:f\mathcal D f\to\mathcal A$. Suppose
$\theta:\Cr(\mathbb F_2)\to\mathcal A$ is a nonzero $*$-homomorphism.
Put $p=\theta(1)$ and $\varphi(b)=\theta(\lambda_{\mathbb F_2}(b))$.
Since $\Phi(p\mathcal Dp)=p\mathcal A p$, any tracial state $\tau$ on
$p\mathcal A p$ gives a state $\omega=\tau\circ\Phi|_{p\mathcal Dp}$ with
\[
 \omega(\varphi(b)x\varphi(b)^*)
 =\tau(\varphi(b)\Phi(x)\varphi(b)^*)
 =\omega(x)\qquad(x\in p\mathcal Dp).
\]
As in the proof of Theorem~\ref{t:A}, complete contractivity of $\theta$
and Propositions~\ref{p:invariant} and~\ref{p:regular} give
\[
 3=\lim_{N\to\infty}\|\mathbf t_N(\varphi)\|^{1/N}
 \le\lim_{N\to\infty}\|\mathbf t_N(\lambda_{\mathbb F_2})\|^{1/N}
 =\sqrt3.
\]
Part (1) follows by taking $\mathcal A$ to be the image of
$\mathcal L(\mathbb F_2)$ and restricting the embedding to $\Cr(\mathbb F_2)$.

For (2), suppose that $\mathcal Q\subseteq f\mathcal D f$ has unit $f$
and a conditional expectation $\Phi:f\mathcal D f\to\mathcal Q$.
Put $\mathcal M=\mathcal B(\ell^2(F))$. Define
\[
 \widetilde\Phi:f\mathcal D f\vtensor\mathcal M
 \longrightarrow\mathcal Q\vtensor\mathcal M,\qquad
 [x_{s,t}]_{s,t\in F}\longmapsto[\Phi(x_{s,t})]_{s,t\in F}.
\]
On every finite matrix compression, $\widetilde\Phi$ agrees with a
matrix amplification of $\Phi$. Hence $\widetilde\Phi$ is well defined,
unital and completely positive even for nonnormal $\Phi$.
Since $\widetilde\Phi$ fixes $\mathcal Q\vtensor\mathcal M$ pointwise,
the multiplicative domain theorem gives bimodularity over
$f\otimes\mathcal M$. For $x\in f\mathcal D f\vtensor\mathcal L(F)$
and $y\in\mathcal L(F)'$ we get
\[
 [\widetilde\Phi(x),f\otimes y]=\widetilde\Phi([x,f\otimes y])=0.
\]
By the commutation theorem for spatial tensor products,
\[
 (\mathcal Q\vtensor\mathcal M)\cap(f\otimes\mathcal L(F)')'
 =\mathcal Q\vtensor\mathcal L(F).
\]
Thus $\widetilde\Phi$ restricts to a conditional expectation from
$f\mathcal D f\vtensor\mathcal L(F)$ onto $\mathcal Q\vtensor\mathcal L(F)$.

The two affine copies of $F$ on $[0,1/2]$ and $[1/2,1]$ give an
embedding $F\times F\hookrightarrow F$. Tensoring the induced inclusion
and the trace-preserving conditional expectation with the identity on
$\mathcal B(\mathscr K)$ gives an embedding
$\iota:\mathcal D\vtensor\mathcal L(F)\to\mathcal D$ and a conditional
expectation $\Psi$ onto $\iota(\mathcal D\vtensor\mathcal L(F))$.
Put $f'=\iota(f\otimes1)$. Since $\Psi$ fixes $f'$, the map
\[
 x\longmapsto\iota\bigl(\widetilde\Phi(\iota^{-1}(\Psi(x)))\bigr)
 \qquad(x\in f'\mathcal D f')
\]
is a conditional expectation onto $\iota(\mathcal Q\vtensor\mathcal L(F))$.
Composing the assumed nonzero $*$-homomorphism
$\Cr(\mathbb F_2)\to\mathcal Q\vtensor\mathcal L(F)$ with $\iota$ gives
a nonzero $*$-homomorphism into the finite algebra
$\iota(\mathcal Q\vtensor\mathcal L(F))$ with expectation, contradicting
the norm comparison in the proof of (1).

Finally, an amenable $\mathcal Q$ admits an embedding with expectation
into some $\mathcal B(\mathscr K)$, and the slice map
$\id\otimes\tau_F$ gives an expectation onto
$\mathcal B(\mathscr K)\otimes1$ in $\mathcal D$. Any von Neumann
subalgebra of a finite corner of $\mathcal L(F)$ also admits a
trace-preserving conditional expectation.
\end{proof}

For the measure equivalence embedding in Section~\ref{s:intro}, the
restriction of $\theta$ to $\Cr(\mathbb F_2)$ satisfies the hypothesis
of Corollary~\ref{c:expectation}(2). Recall that
$\mathcal Q=M_n(\C)\vtensor\mathcal Q_0^{\mathrm{op}}$.
If $\mathcal Q_0$ were amenable, then $\mathcal Q$ would be amenable.
If $\mathcal Q_0$ embedded normally into $\mathcal L(F)$, then
$\mathcal Q$ would embed normally into a corner of $M_n(\mathcal L(F))$,
since $\lambda_F(g)^{\mathrm{op}}\mapsto\lambda_F(g^{-1})$ gives an
isomorphism $\mathcal L(F)^{\mathrm{op}}\cong\mathcal L(F)$.
The corner admits a trace-preserving conditional expectation onto
the image of $\mathcal Q$, again contradicting the corollary.

\subsection{Nonuniformity of the growth rate}\label{ss:nonuniform}
Theorem~\ref{t:B} gives the growth rate $q$ for each fixed
representation. Taking the infimum over representations at each
radius gives the growth rate $\sqrt q$ of the left regular
representation.

\begin{corollary}\label{c:nonuniform}
Let $2\le r<\infty$, $q=2r-1$ and let $\Phi$ be the set of
homomorphisms
$\varphi:\mathbb F_r\to\mathrm U(\Cr(F))$. Then
\[
 \lim_{N\to\infty}\left(\inf_{\varphi\in\Phi}
       \|\mathbf t_N(\varphi)\|^{1/N}\right)
 =\sqrt q<q=
 \inf_{\varphi\in\Phi}\left(\lim_{N\to\infty}
       \|\mathbf t_N(\varphi)\|^{1/N}\right).
\]
The equalities still hold if we require $\varphi(s_1)=\lambda_F(g)$
for the first free generator $s_1$ and a fixed $g\in F\setminus\{e\}$.
\end{corollary}

\begin{proof}
Put $\mathcal A=\Cr(F)$ and let $\mathbb F_\infty$ be the free
group on countably many generators. By the selflessness theorem of
Bruce and Geffen \cite[Theorem~B]{BG} and Robert's characterization
\cite[Theorem~2.6(v) and (1.2)]{Rob}, there is a unital embedding
\[
 \Cr(F*\mathbb F_\infty)\longrightarrow\mathcal A^\omega
\]
that is diagonal on $\mathcal A$. Here $\mathcal A^\omega$ denotes
the norm ultrapower for an ultrafilter $\omega$, and the reduced
free product of $\mathcal A$ and $\Cr(\mathbb F_\infty)$ with their
canonical traces is $\Cr(F*\mathbb F_\infty)$.

Fix $g\in F\setminus\{e\}$. Map $s_1$ to $g$ and the other basis
elements to distinct free generators of $\mathbb F_\infty$.
Since $g$ has infinite order, this identifies $\mathbb F_r$ with
a subgroup of $F*\mathbb F_\infty$. The image of
$\lambda_{\mathbb F_r}(s_1)$ is represented by the constant family
$(\lambda_F(g))_i$. If $(x_i)_i$ represents the image of any other
generator, both $x_i^*x_i$ and $x_ix_i^*$ converge in norm to $1$
along $\omega$. Taking the polar unitary wherever $x_i$ is invertible
and $1$ elsewhere gives a representative consisting of unitaries.
The resulting tuples define homomorphisms $\varphi_i\in\Phi$ with
$\varphi_i(s_1)=\lambda_F(g)$.

For fixed $N$, finite matrix amplification commutes with norm
ultrapowers. Hence
\[
 \lim_{i\to\omega}\|\mathbf t_N(\varphi_i)\|
 =\|\mathbf t_N(\lambda_{\mathbb F_r})\|.
\]
Since $\omega$ is closed under finite intersections, the approximation
holds simultaneously for any finite set of radii.
By \eqref{eq:elementary},
\[
 \sqrt{|B_N|}\le\inf_{\varphi\in\Phi}\|\mathbf t_N(\varphi)\|
 \le\|\mathbf t_N(\lambda_{\mathbb F_r})\|.
\]
Both bounds still hold with the prescribed value at $s_1$.
Taking $N$-th roots and applying Proposition~\ref{p:regular} gives
the first equality. The second follows from Theorem~\ref{t:B}.
\end{proof}

\section{Proof of Theorem~\ref{t:C}}\label{s:applications}

The orbit relation of the Bernoulli shift of $F$ with nontrivial
base contains the orbit relation of an essentially free measure
preserving $\mathbb F_2$-action by \cite[Theorem~1]{GL},
\cite[Theorem~1.1]{Bow} and the nonamenability of $F$ \cite{O}.
For the generalized Bernoulli action indexed by the dyadic rationals
in $(0,1)$, we prove that no restriction of the orbit relation to a
set of positive measure contains the orbit relation of such an
action. We also show that every subrelation of each restriction has
cost at most one.

Let $\mathsf S$ be a countable Borel equivalence relation on a
standard Borel space $W$ preserving a probability measure $\eta$.
By a \emph{measured subrelation} of $\mathsf S$ we mean a Borel
subequivalence relation on $W$. We identify two such relations if
they agree on a common conull Borel set. We call $\mathsf S$
\emph{hyperfinite} if, on a conull Borel set, it is an increasing
union of Borel subequivalence relations with finite classes.
For a measurable $A\subseteq W$ of positive measure we take a Borel
representative and equip the restriction
$\mathsf S|_A=\mathsf S\cap(A\times A)$ with the normalized measure
$\eta_A=\eta(A)^{-1}\eta|_A$.

\subsection{The generalized Bernoulli action and the crossed product}\label{ss:action}
Recall that $F$ acts on $D=\Z[1/2]\cap(0,1)$ by $g\cdot t=g(t)$.
Let $(Y_0,\mu_0)$ be a standard probability space with $\mu_0$ not
concentrated at one point. The generalized Bernoulli action of $F$
on the product space $(Y,\mu)=(Y_0^D,\mu_0^D)$ is given by
\[
 (gy)_t=y_{g^{-1}(t)}\qquad(g\in F,\ y=(y_t)_{t\in D}\in Y,\ t\in D).
\]
Each $g\in F$ permutes the coordinates and hence preserves $\mu$.
The orbit relation is $\mathsf R=\{(y,gy):y\in Y,\ g\in F\}$.

For $g\in F\setminus\{e\}$, choose $t\in D$ with $gt\ne t$.
Since $g$ is increasing, the points $g^jt$, $j\ge0$, are distinct.
If $gy=y$, then $y_{g^jt}=y_t$ for all $j\ge0$. Since $\mu_0$ is not a
point mass, $c=\sup_{s\in Y_0}\mu_0(\{s\})<1$. By independence, for
every $n\ge2$,
\[
 \mu\{y:gy=y\}
 \le \mu\{y:y_t=y_{gt}=\cdots=y_{g^{n-1}t}\}
 =\int_{Y_0}\mu_0(\{s\})^{n-1}\,d\mu_0(s)\le c^{n-1}.
\]
Since $F$ is countable, the free part
$\{y\in Y:gy\ne y\text{ for every }g\ne e\}$ is conull. Thus the
$F$-action is essentially free.

Let $a\in F$ be the piecewise linear map taking $0,1/4,1/2,1$ to
$0,1/2,3/4,1$, respectively, and affine between consecutive points.
For cylinder sets $A,B$ depending on finite coordinate sets
$D_1,D_2\subset D$, respectively, $a^nt\to1$ for each $t\in D$
implies $a^nD_1\cap D_2=\varnothing$ for all large $n$.
Independence gives $\mu(a^nA\cap B)=\mu(A)\mu(B)$ for all sufficiently large $n$.
Approximating arbitrary measurable sets by cylinder sets gives mixing
of $a$, hence ergodicity of the $F$-action.

Suppose that the orbit relation $\mathsf R$ is hyperfinite. On an invariant
conull subset of the free part, write $\mathsf R=\bigcup_{n\ge1}\mathsf R_n$ for an
increasing sequence of finite subrelations. Define
\[
 A_n(y)=\{g\in F:(y,gy)\in\mathsf R_n\},\qquad
 f_{n,y}=\frac{\mathbf 1_{A_n(y)}}{|A_n(y)|},\qquad
 m_n=\int_Y f_{n,y}\,d\mu(y).
\]
Each $m_n$ is a probability density in $\ell^1(F)$. Fix $h\in F$.
If $(y,hy)\in\mathsf R_n$, then
$A_n(hy)=A_n(y)h^{-1}$, so $f_{n,hy}(g)=f_{n,y}(gh)$.
By invariance of $\mu$,
\begin{align*}
 \|m_n(\,\cdot\,h)-m_n\|_1
 &\le\int_Y\|f_{n,y}(\,\cdot\,h)-f_{n,hy}\|_1\,d\mu(y)\\
 &\le2\mu\{y:(y,hy)\notin\mathsf R_n\}\longrightarrow0.
\end{align*}
Any weak$^*$ cluster point of $(m_n)$ in $\ell^\infty(F)^*$ is a right
invariant mean on $F$, contradicting \cite{O}. Hence $\mathsf R$ is nonamenable
by the Connes--Feldman--Weiss theorem \cite{CFW}.

The choice of $D$ as the index set allows us to apply
Theorem~\ref{t:A} via a normal unital trace-preserving embedding
\begin{equation}\label{eq:crossed}
 \mathcal P=L^\infty(Y,\mu)\rtimes F\hookrightarrow\mathcal L(F).
\end{equation}
Let $\Z^{(D)}$ be the group of finitely supported functions $D\to\Z$,
with $F$ acting by permuting coordinates. By Fujiwara
\cite[Proposition~1.5 and Section~3]{Fuji}, the permutational wreath
product $\Z^{(D)}\rtimes F$ embeds into $F$. In Fujiwara's construction
we take the subgroup with both endpoint coordinates equal to zero.
Let $m$ be Haar probability measure on the circle $\mathbb T$.
The Fourier transform gives
\[
 L^\infty(\mathbb T^D,m^D)\rtimes F
 \cong\mathcal L\bigl(\Z^{(D)}\rtimes F\bigr)\hookrightarrow\mathcal L(F).
\]
Let $w_g\in\mathcal P$ and $\widetilde w_g\in L^\infty(\mathbb T^D,m^D)\rtimes F$
be the canonical unitaries implementing $g\in F$. The generator of
the copy of $\Z$ at $t$ corresponds to the coordinate function
$c_t(z)=z_t$, and $\widetilde w_g c_t\widetilde w_g^*=c_{gt}$.
Choose a measurable map $\psi:\mathbb T\to Y_0$ with $\psi_*m=\mu_0$.
The coordinate map $\psi^D:\mathbb T^D\to Y$ satisfies
$\psi^D(gz)=g\psi^D(z)$ and $(\psi^D)_*m^D=\mu$.
Equivariance of $\psi^D$ gives a $*$-homomorphism on finite Fourier sums
\[
 \sum_{g\in F}f_gw_g\longmapsto\sum_{g\in F}(f_g\circ\psi^D)\widetilde w_g.
\]
The $*$-homomorphism preserves the trace since
$\int_{\mathbb T^D}f_e\circ\psi^D\,dm^D=\int_Y f_e\,d\mu$.
The tracial GNS construction extends the map to a normal unital
embedding $\mathcal P\hookrightarrow L^\infty(\mathbb T^D,m^D)\rtimes F$,
giving \eqref{eq:crossed}.

\subsection{The full group of a restriction}
Via \eqref{eq:crossed} we regard $\mathcal P=L^\infty(Y,\mu)\rtimes F$
as a subalgebra of $\mathcal L(F)$. Recall that for $g\in F$ and
$f\in L^\infty(Y,\mu)$,
\[
 w_gfw_g^*=f\circ g^{-1},\qquad
 \tau_F(w_g f)=\mathbf 1_{\{e\}}(g)\int_Y f\,d\mu.
\]
Fix a measurable set $B\subseteq Y$ with $\mu(B)>0$ and put
$\mu_B=\mu(B)^{-1}\mu|_B$ and $p=\mathbf 1_B$.

To exclude essentially free measure preserving $\mathbb F_2$-actions
with orbits in $\mathsf R|_B$, we represent the full group by unitaries
in $p\mathcal P p$. Their traces recover the measures of the fixed
point sets.

The full group $[\mathsf R|_B]$ consists of the invertible measure
preserving transformations $T$ of $(B,\mu_B)$ satisfying
$(y,Ty)\in\mathsf R|_B$ for almost every $y\in B$.

For $T\in[\mathsf R|_B]$, put $A_g(T)=\{y\in B:Ty=gy\}$ for $g\in F$.
Essential freeness of the $F$-action and invertibility of $T$ give
\[
 B=\bigsqcup_{g\in F}A_g(T)=\bigsqcup_{g\in F}gA_g(T)
 \quad\text{modulo null sets}.
\]
The partial isometry $w_g\mathbf 1_{A_g(T)}$ has initial projection
$\mathbf 1_{A_g(T)}$ and final projection $\mathbf 1_{gA_g(T)}$.
The two partitions of $B$ therefore give a strongly convergent sum
\[
 z_T=\sum_{g\in F}w_g\mathbf 1_{A_g(T)}\in\mathrm U(p\mathcal P p).
\]
For $T,S\in[\mathsf R|_B]$ and $g,h\in F$, the covariance relation gives
\[
 (w_g\mathbf 1_{A_g(T)})(w_h\mathbf 1_{A_h(S)})
 =w_{gh}\mathbf 1_{A_h(S)\cap h^{-1}A_g(T)}.
\]
The sets $A_h(S)\cap h^{-1}A_g(T)$ partition $B$ modulo null sets,
as do their images under $TS$. The double sum therefore converges
strongly in any order. Grouping by $k=gh$ gives $z_Tz_S=z_{TS}$, since
\[
 A_k(TS)=\bigsqcup_{gh=k}\bigl(A_h(S)\cap h^{-1}A_g(T)\bigr)
 \quad\text{modulo null sets}.
\]
Only the term with $g=e$ contributes to the normalized trace on $p\mathcal P p$.
Hence
\[
 \tau_p(z_T)=\frac{\tau_F(z_T)}{\tau_F(p)}
 =\frac{\mu(A_e(T))}{\mu(B)}=\mu_B\{y\in B:Ty=y\}.
\]

Suppose that $\mathsf R|_B$ contains the orbit relation of an
essentially free probability measure preserving action
$\mathbb F_2\curvearrowright(B,\mu_B)$. Then $T_s:y\mapsto sy$ belongs
to $[\mathsf R|_B]$ for every $s\in\mathbb F_2$, so $s\mapsto z_{T_s}$
is a unitary representation of $\mathbb F_2$ in $p\mathcal P p$.
For every $s\ne e$, essential freeness gives
\[
 \tau_p(z_{T_s})=\mu_B\{y\in B:sy=y\}=0.
\]
Thus the two free generators give free Haar unitaries in
$p\mathcal P p$. By Section~\ref{ss:groups} they generate a copy of
$\mathcal L(\mathbb F_2)$ in $p\mathcal L(F)p$, contradicting
Theorem~\ref{t:A}. This proves Theorem~\ref{t:C}(1).

\subsection{Cost and treeability}
A \emph{graphing} of a measured equivalence relation $\mathsf S$ on
$(W,\eta)$ is a countable family $(T_i)$ of partial measure preserving
isomorphisms whose graphs generate $\mathsf S$ almost everywhere.
The \emph{cost} $C_\eta(\mathsf S)$ is the infimum of
$\sum_i\eta(\operatorname{dom}T_i)$ over all graphings of $\mathsf S$.
We call $\mathsf S$ \emph{treeable} if some graphing induces a tree on
almost every class.

A subrelation of cost greater than one need not be ergodic. Following
Kechris \cite[proof of Lemma~12.3]{K}, we obtain a free $\mathbb F_2$-action
on an invariant set of positive measure. This is why we proved
Theorem~\ref{t:C}(1) for every restriction of positive measure.

\begin{lemma}\label{l:cost}
Let $\mathsf S$ be a countable Borel equivalence relation on a
standard Borel space $W$ preserving a probability measure $\eta$.
If $C_\eta(\mathsf S)>1$, there is an $\mathsf S$-invariant Borel set
$A\subseteq W$ of positive measure such that $\mathsf S|_A$ contains
the orbit relation of a free Borel action of $\mathbb F_2$ preserving
$\eta_A$.
\end{lemma}

\begin{proof}
Denote by $\mathfrak M_{\mathrm{erg}}(\mathsf S)$ the standard Borel
space of ergodic $\mathsf S$-invariant probability measures. We keep
the same Borel relation $\mathsf S$ throughout the proof. By the
ergodic decomposition and the cost formula
\cite[Theorem~18.5 and Corollary~18.6]{KM}, there is an $\mathsf S$-invariant
Borel map $\kappa:W\to\mathfrak M_{\mathrm{erg}}(\mathsf S)$ such that
$\nu(\kappa^{-1}(\{\nu\}))=1$ for every $\nu\in\mathfrak M_{\mathrm{erg}}(\mathsf S)$
and
\begin{equation}\label{eq:integral}
 C_{\eta'}(\mathsf S)=\int_W C_{\kappa(w)}(\mathsf S)\,d\eta'(w)
\end{equation}
for every $\mathsf S$-invariant probability measure $\eta'$.

For $\varepsilon>0$, let
$Z_\varepsilon=\{\nu:C_\nu(\mathsf S)>1+\varepsilon\}$.
Each $Z_\varepsilon$ is universally measurable since $\{\nu:C_\nu(\mathsf S)<t\}$
is analytic for each $t$ \cite[Proposition~18.1]{KM}. By \eqref{eq:integral},
\[
 1<C_\eta(\mathsf S)
 =\int C_\nu(\mathsf S)\,d(\kappa_*\eta)(\nu),
\]
so $\kappa_*\eta(Z_\varepsilon)>0$ for some $\varepsilon>0$.
Choose a Borel set $Z\subseteq Z_\varepsilon$ of positive
$\kappa_*\eta$-measure and put $A=\kappa^{-1}(Z)$.

Suppose that $w\in A$ has a finite class $O$ of cardinality $k$.
The uniform probability $\nu_O$ on $O$ is ergodic and invariant.
Since $\nu_O(\kappa^{-1}(\{\nu_O\}))=1$, we have $\kappa(w)=\nu_O$.
Joining the $k$ points along a path gives
\[
 1+\varepsilon<C_{\nu_O}(\mathsf S)\le(k-1)/k<1,
\]
a contradiction. Thus every $\mathsf S|_A$-class is infinite, so
$\mathsf S|_A$ is aperiodic.

Let $\eta'$ be any $\mathsf S|_A$-invariant probability measure. Since $A$ is
$\mathsf S$-invariant, extending $\eta'$ by zero off $A$ gives an $\mathsf S$-invariant
probability measure on $W$. Restricting graphings to $A$ or extending
graphings over the $\eta'$-null set $W\setminus A$ preserves cost.
By \eqref{eq:integral}, even when $\eta'$ is singular to $\eta$, we have
\[
 C_{\eta'}(\mathsf S|_A)=C_{\eta'}(\mathsf S)
 =\int_A C_{\kappa(w)}(\mathsf S)\,d\eta'(w)\ge1+\varepsilon.
\]
Thus $\mathsf S|_A$ admits no invariant probability measure of cost
one. By Kechris and Miller \cite[Proposition~28.8]{KM},
$\mathsf S|_A$ contains the orbit relation of a free Borel action of
$\mathbb F_2$ on $A$. For each $s\in\mathbb F_2$, the graph of
$w\mapsto sw$ lies in $\mathsf S|_A$, so $s$ preserves $\eta_A$.
\end{proof}

\begin{proof}[Completion of the proof of Theorem~\ref{t:C}]
Let $\mathsf S\subseteq\mathsf R|_B$. If $C_{\mu_B}(\mathsf S)>1$, Lemma~\ref{l:cost}
gives a positive measure set $A\subseteq B$ on which $\mathsf S|_A$
contains the orbit relation of a free measure preserving $\mathbb F_2$-action,
contradicting Theorem~\ref{t:C}(1) for $(A,\mu_A)$.
Suppose that $\mathsf S$ is treeable. Let $A$ be the union of the infinite
$\mathsf S$-classes. Then $\mathsf S|_{B\setminus A}$ is hyperfinite.
If $\mu(A)>0$, the cost bound for $\mathsf S|_A\subseteq\mathsf R|_A$
gives $C_{\mu_A}(\mathsf S|_A)\le1$. An aperiodic relation has cost at least
one, and an aperiodic treeable relation of cost one is hyperfinite
almost everywhere
\cite[Proposition~III.3, Theorem~IV.1 and Corollary~IV.2]{Gab}.
Hence $\mathsf S$ is hyperfinite almost everywhere, proving Theorem~\ref{t:C}(2).
\end{proof}

In particular, $C_\mu(\mathsf R)=1$ since almost every $\mathsf R$-class is infinite.
Theorem~\ref{t:C}(1) holds for every noncyclic free group in place of
$\mathbb F_2$, by restriction to a subgroup of rank two.

\subsection{A Borel consequence}
For $x,y\in\{0,1\}^{\N}$, write $x\,\mathsf E_0\,y$ if $x_n=y_n$ for
all sufficiently large $n$. Kechris and Miller \cite[Problem~28.7]{KM}
asked whether every aperiodic countable Borel equivalence relation
$\mathsf E$ on a standard Borel space $W$ has an invariant Borel
restriction isomorphic to $\mathsf E_0$ or contains the orbit relation
of a free Borel action of $\mathbb F_2$ on $W$. Corollary~\ref{c:borel}
answers the question of Kechris and Miller and the inclusion question
in \cite[Problem~8.50]{CBER} in the negative.

\begin{samepage}
\begin{corollary}\label{c:borel}
There is an aperiodic countable Borel equivalence relation $\mathsf E$ on a
standard Borel space $W$ with the following properties.
\begin{enumerate}
 \item $\mathsf E$ admits an invariant probability measure, and $\mathsf E$ is not
 $\nu$-hyperfinite for any $\mathsf E$-invariant probability measure $\nu$.
 \item There is no free Borel action of $\mathbb F_2$ on $W$ whose orbit
 relation is contained in $\mathsf E$.
\end{enumerate}
\end{corollary}
\end{samepage}

\begin{proof}
Fix a Borel model of the generalized Bernoulli action in
Section~\ref{ss:action}. Let $W$ be its free part and put
$\mathsf E=\mathsf R|_W$. Then $W$ is an invariant Borel
set of full measure, every $\mathsf E$-class is infinite and $\mu|_W$ is
$\mathsf E$-invariant.

For any $\mathsf E$-invariant probability measure $\nu$ on $W$, the action of
$F$ on $(W,\nu)$ is free and measure preserving. If $\mathsf E$ were
$\nu$-hyperfinite, the argument in Section~\ref{ss:action} applied to
$(W,\nu)$ would give a right invariant mean on the nonamenable group
$F$, proving (1). In particular, no invariant Borel restriction
$\mathsf E|_A$ is Borel isomorphic to $\mathsf E_0$. A Borel isomorphism
would pull the fair product measure on $\{0,1\}^{\N}$ back to an
$\mathsf E|_A$-invariant probability measure on $A$. Extending the
pullback measure by zero off $A$ would contradict (1), since
$\mathsf E_0$ is hyperfinite.

Finally, suppose a free Borel action of $\mathbb F_2$ on $W$ has
orbit relation contained in $\mathsf E$. For each $s\in\mathbb F_2$,
put $Ty=sy$. The sets $A_g=\{y\in W:Ty=gy\}$ partition $W$.
For any Borel $B\subseteq W$,
\[
 \mu(TB)=\sum_{g\in F}\mu\bigl(g(B\cap A_g)\bigr)
 =\sum_{g\in F}\mu(B\cap A_g)=\mu(B).
\]
Thus the $\mathbb F_2$-action preserves $\mu|_W$, contradicting
Theorem~\ref{t:C}(1) with $B=W$.
\end{proof}

\subsection{The cost spectrum}\label{ss:spectrum}
Kechris \cite[p.~719]{K21} asked whether the cost spectrum of an
ergodic nonhyperfinite relation of cost one must differ from $\{1\}$,
the cost spectrum of an ergodic hyperfinite relation on a nonatomic
probability space. We give a negative answer. For every set $B$ of
positive measure, Theorem~\ref{t:C}(1) forces each factor relation
arising in the definition of $\operatorname{CSp}(\mathsf R|_B)$ to
have cost one. To show that the relative costs are also one, we
use Theorem~\ref{t:C}(2) to prove that the corresponding kernel
relations are finitely generated.

We recall the definitions from \cite[\S\S17.1 and 17.6]{K}.
Let $\mathsf S$ be a countable probability measure preserving
equivalence relation on a nonatomic standard probability space
$(W,\eta)$. For a nonatomic $\sigma$-subalgebra $\mathcal A$ of the
measure algebra of $(W,\eta)$, write
\[
 [\mathsf S]^{\mathcal A}=\{T\in[\mathsf S]:T\mathcal A=\mathcal A\}.
\]
We say that $\mathcal A$ \emph{generates} $\mathsf S$ if some countable
subgroup of $[\mathsf S]^{\mathcal A}$ generates $\mathsf S$.
The \emph{relative cost} $C_{\mathcal A}(\mathsf S)$ is defined by
restricting the infimum for cost to graphings whose partial
isomorphisms $T:U\to V$ satisfy $U,V\in\mathcal A$ and
$T(\mathcal A|_U)=\mathcal A|_V$. The \emph{cost spectrum}
$\operatorname{CSp}(\mathsf S)$ consists of these relative costs
as $\mathcal A$ ranges over all such generating subalgebras.

\begin{corollary}\label{c:spectrum}
For every measurable $B\subseteq Y$ of positive measure,
$\operatorname{CSp}(\mathsf R|_B)=\{1\}$ with respect to $\mu_B$.
\end{corollary}

\begin{proof}
Put $\mathsf S=\mathsf R|_B$ and $\eta=\mu_B$. The restriction
is ergodic and $\eta$ is nonatomic. Fix a generating subalgebra
$\mathcal A$ and let $\pi:(B,\eta)\to(X,\nu)$ be the corresponding
factor map. Thus $\mathcal A$ consists of inverse images of
measurable sets modulo null sets. Each $T\in[\mathsf S]^{\mathcal A}$
induces an automorphism $\widehat T$ of $(X,\nu)$ with
$\pi T=\widehat T\pi$. Choose a countable dense subgroup $\Lambda$
of $[\mathsf S]^{\mathcal A}$ in the uniform topology. Then $\Lambda$
generates $\mathsf S$, and the automorphisms $\widehat T$ for
$T\in\Lambda$ generate the factor relation $\mathsf T$
\cite[\S17.1]{K}. The inverse image of a $\mathsf T$-invariant set
is $\Lambda$-invariant, so $\mathsf T$ is ergodic. Since $\nu$ is
nonatomic, $\mathsf T$ is aperiodic almost everywhere.

Suppose $C_\nu(\mathsf T)>1$. By Lemma~\ref{l:cost} and ergodicity,
there is an essentially free measure preserving action of $\mathbb F_2$
with orbits in $\mathsf T$. We lift this action to $B$ as suggested
by Kechris \cite[p.~719]{K21} (see also \cite[p.~123]{K}).
By \cite[Proposition~17.1]{K}, the map
$[\mathsf S]^{\mathcal A}\to[\mathsf T]$, $T\mapsto\widehat T$, is
onto. Lift the two generators to $[\mathsf S]^{\mathcal A}$. They
define an action of $\mathbb F_2$ on $B$ with orbits in $\mathsf S$.
For $s\ne e$, the identity $\pi(sy)=s\pi(y)$ gives
$\eta\{y:sy=y\}\le\nu\{x:sx=x\}=0$. The lifted action is
essentially free, contradicting Theorem~\ref{t:C}(1).
Thus $C_\nu(\mathsf T)=1$ by aperiodicity.

To apply \cite[Theorem~17.27]{K}, it remains to prove that the kernel
relation
\[
 \mathsf S_\pi=\{(y,z)\in\mathsf S:\pi(y)=\pi(z)\}
\]
is finitely generated. Let $A$ be the union of its infinite classes.
If $\eta(A)>0$, the aperiodic subrelation
$\mathsf S_\pi|_A\subseteq\mathsf R|_A$ has cost one for
$\eta_A=\mu_A$ by Theorem~\ref{t:C}(2) and the lower bound for
aperiodic relations. By Le Ma\^itre
\cite[Proposition~5.1]{LM}, its full group has two topological
generators in the uniform topology. They generate the relation
modulo null sets, since the full group of the subrelation they
generate is closed in this topology \cite[\S17.1]{K}. On $B\setminus A$, one Borel
automorphism suffices, obtained by cycling through each finite
class in a fixed Borel linear order. Extending these transformations
by the identity off their respective domains proves finite generation.

It follows from \cite[Theorem~17.27]{K} that
$C_{\mathcal A}(\mathsf S)=C_\nu(\mathsf T)=1$.
This holds for every generating $\mathcal A$, including the
whole measure algebra.
\end{proof}

\section*{AI Use Declaration}

During the preparation of this article, the authors used ChatGPT
and Codex (\mbox{OpenAI}), including the \mbox{GPT-6.3 Astra} model,
for mathematical discussion and for assistance in developing and
checking arguments, checking references, and editing the exposition.
The authors reviewed and revised the material and take full
responsibility for all mathematical statements, proofs, references,
and the final text.

\end{document}